\documentclass[12pt,british]{article}
\usepackage{color}
\usepackage{babel}
\usepackage{amsmath,amsthm}
\usepackage{amsfonts}
\usepackage{amssymb}
\usepackage{graphicx}
\usepackage[utf8]{inputenc}
\usepackage{multicol}
\usepackage[all]{xy}
\usepackage{bbm,enumerate}
\usepackage{geometry}
\usepackage[sharp]{easylist}

\newtheorem{theorem}{Theorem}

\newtheorem{corollary}[theorem]{Corollary}

\newtheorem{lemma}[theorem]{Lemma}
\newtheorem{proposition}[theorem]{Proposition}

\theoremstyle{definition}

\newtheorem{definition}[theorem]{Definition}

\newtheorem{remark}[theorem]{Remark}

\newcommand{\z}{\mathbb{Z}}
\newcommand{\zsz}{\mathbb{Z} \oplus \mathbb{Z}}

\newcommand{\ztwo}{\mathbb{Z}_2}

\newcommand{\id}{\mathbbm{1}}
\newcommand{\free}{\mathcal{F}}

\usepackage[%pdftex,                %
bookmarks=true,
breaklinks=true,
bookmarksnumbered = true,%     % Signets numérotés
colorlinks= true,%     % Liens en couleur
urlcolor= green,
anchorcolor = yellow,
citecolor=blue,%  % Couleur des liens externes
]{hyperref}                   % Utilisation de HyperTeX

\begin{document}

\title{The Borsuk--Ulam property for homotopy classes on torus bundle over $S^{1}$ with exceptional monodromy matrices}
\author{DACIBERG LIMA GON\c{C}ALVES
~\footnote{Departamento de Matemática, IME, Universidade de São Paulo, Rua do Matão, 1010 CEP: 05508-090, São Paulo, SP, Brazil. 
e-mail: \texttt{dlgoncal@ime.usp.br}}
\and
VINICIUS CASTELUBER LAASS
~\footnote{Universidade Federal da Bahia, IME, Departamento de Matemática, Av.\ Milton Santos, S/N Ondina CEP: 40170-110, Salvador, BA, Brazil. 
e-mail: \texttt{vinicius.laass@ufba.br}} 
\and
WESLEM LIBERATO SILVA
~\footnote{Departamento de Ciências Exatas, Universidade Estadual de Santa Cruz, Rodovia Jorge Amado, Km 16, Bairro Salobrinho, CEP 45662-900, Ilhéus-BA, Brazil.
e-mail: \texttt{wlsilva@uesc.br}}
%\thanks{}
}
%
%\date{December 26, 2015}
\maketitle

%%%%%%%%%%%%%%%%%%%%%%%%%%%%%%%%%%%%%%%%%%%%%%%%%%%%%%%%%%%%%%%%%%%%%%%%%%%%%%%%%%%%%%%%%%%%%%%%%%%%%%%%%%%%%%%%%%%%%%%%%%%%%%%%%%%%%%%%
% ABSTRACT
%%%%%%%%%%%%%%%%%%%%%%%%%%%%%%%%%%%%%%%%%%%%%%%%%%%%%%%%%%%%%%%%%%%%%%%%%%%%%%%%%%%%%%%%%%%%%%%%%%%%%%%%%%%%%%%%%%%%%%%%%%%%%%%%%%%%%%%%

		                \begin{abstract}
%\textcolor{red}{W!30-10 Tenho uma segunda proposta de resumo, veja a seguir: 
We study the Borsuk--Ulam property for homotopy classes of self-maps on torus bundles over $S^1$ with exceptional monodromy matrices. The case
$A=\left(\begin{array}{cc}1 & n \\ 0 & 1\end{array}\right)$,
$n\geq 0$, has been studied previously. For all remaining exceptional matrices whose associated bundles admit a free involution over $S^1$, we determine the homotopy classes with this property for each such involution. Our approach uses explicit presentations of the ordered and unordered parametrized braid groups on two strings and an algebraic criterion for the Borsuk--Ulam property.
\end{abstract}

        %  For all exceptional matrices  $A\in GL(2,Z)$ with    $A \ne 
        %%\left[\begin{array}{cc}
		%	1 & n \\
		%	0 & 1 \\
		%\end{array}\right],$ $n\geq 0,$  such that  the    torus  fiber bundles  
        %$\mathcal{MA}$   over  $S^1$ admits  a free  involutions  over $S^1$ such that  the orbit space is  homemorphic to torus fiber  bundles    over  $S^1$, we compute the parametrized braids groups (ordered and unordered) on two strings of these fibrations, and      
		  % the homotopy classes of self maps  on $\mathcal{MA}$ over  $S^1$.  %For each  such free involution $\tau$
		  %over  $S^1$ on  $\mathcal{MA}$,   we characterize   the homotopy classes of self maps over $S^1$  that have  the Borsuk--Ulam property.   The  case where  $A = \left[\begin{array}{cc}
		%	1 & n \\
	%		0 & 1 \\
		%\end{array}\right],$ $n\geq 0$ 
%with respect to an arbitrary free involution is known.    

{\section{Introduction}\label{introduction}
In the early twentieth century, St.~Ulam conjectured that if $ f\colon\thinspace \mathbb{S}^n \to \mathbb{R}^n $ is a continuous map, there exists $ x \in \mathbb{S}^n$ such that $ f ( A (x)) = f (x) $, where $ A\colon\thinspace  \mathbb{S}^n \to \mathbb{S}^n $ is the antipodal map. The confirmation of this result by K.~Borsuk in  1933~\cite{Bor}, known as the Borsuk-Ulam theorem, was the beginning of what we now refer to as {\it Borsuk-Ulam type theorems} or the {\it Borsuk-Ulam property}. More information about the history and some applications of the Borsuk-Ulam theorem may be found 
%The several references, the one here and several in all the others until the end of the introduction, should be references  which appear in the works with John e Vinicius. Copy and paste?}
in~\cite{Mato}, for example.

One natural  generalisation of the classical Borsuk-Ulam theorem that only recently has been studied (see  \cite{GonGua} for example) is to substitute $\mathbb{S}^n$ and $\mathbb{R}^n$ by other spaces and to replace the antipodal map by a free involution. A natural question is the following: does every continuous map collapse an orbit of the involution? More precisely, given topological spaces $M$ and $N$  such that $M$ admits a free involution $\tau$, we say that the triple {\it $(M , \tau ; N)$ has the Borsuk-Ulam property} if for every continuous map $f\colon\thinspace  M \to N$, there exists a point $x \in M$ such that $f(\tau(x)) = f(x)$. We emphasize that in the work  \cite{GonGua}  the authors used braid groups of surfaces to study this new context of the Borsuk-Ulam theorem for maps between closed surfaces.

More recently, another natural and more refined problem that generalises the Borsuk-Ulam theorem arose, namely the question of the classification of the free homotopy classes of maps between $M$ and $N$, where $M$ is equipped with a free $\z_2$-action for which every representative map of a given homotopy class collapses an orbit of the action. This problem was solved by the authors in three recent papers in the cases where $M$ and $N$ are compact surfaces without boundary of Euler characteristic zero
~\cite{GonGuaLaa1,GonGuaLaa2,GonGuaLaa3}. 
The results depend on the choice of free involution on $M$, and once more, braid theory plays an important r\^ole in the solution of the problem.

A natural generalization is to study the Borsuk-Ulam  property in the setting of  maps  over $B$ which is defined as follows.%given a fiber bundle $F \to M \stackrel{p}{\to} B,$ a fiber-preserving map $f: M \to M,$ over $B,$ and $\tau$ a fiber-preserving free involution on $M,$ we would like to know when a given homotopy class $\delta,$ over $B,$ has the Borsuk-Ulam property with respect to $\tau.$ The focus of this paper is to study this problem in the case where $B$ is the circle and $F$ is the torus. 
  Let   $\mathcal{F}_1:=F_1 \to M_1 \to  B$ , $\mathcal{F}_2=F_2 \to M_2\to B$ two fiber bundles over a space $B$ with fibers $F_1, F_2$ 
%two closed surfaces, respectively, 
where $M_1$ is  endowed with a free involutions $\tau$ over  $B$. The Borsuk-Ulam property  for maps over $B$ has been a topic of interest and subject of many research works. Notable the seminal work by  Dold  \cite{Do} which has motivated many later works. 
% and   $S_i\ne S^2, RP^2$ $i=1,2$.    
  A homotopy class 
$\delta \in [M_1, M_2]_{B},$ over $B,$ is said to have the Borsuk--Ulam property with respect to $\tau$ if for every 
 $f: M_1 \to M_2$ over $B$  which represents $\delta$ there exists a point $x \in M_1$ such that $f(\tau(x)) = f(x).$
In \cite{GonLaaSil25}   the question above has been considered and it was shown  that           for a large class of  
 fiber bundles the problem of 
 decide if a homotopy class of maps $f\in [M_1, M_2]_{S^1}$ over  $S^1$ has the Borsuk-Ulam property is equivalent   of an algebraic problem involving a diagram with the fundamental groups of various spaces including the orbit space of $M_1$ by the involution and the so called orbit configuration space of a fiber space (see \cite{GonLaaSil25} 
 for more details).
 As an application in    \cite{GonLaaSil25}   the Borsuk-Ulam problem was solved for the particular case  where the two fiber bundles  are the same and  they are certain torus bundles over the circle  $S^1$. Such fibrations are well known and they have as total space  the  quotient space 
 $$MA = \frac{T \times [0,1]}{([(x,y)],0) \sim (\left[A \left(^{x}_{y} \right) \right],1)},$$ 
 \noindent  where $A$ is a homeomorphism of $T$ induced by an operator in $\mathbb{R}^{2}$ that preserves $ \mathbb{Z} \times \mathbb{Z}$. The space $MA$ is a fiber bundle over the circle $S^{1}$ where the fiber is the torus. $A$ is called the monodromy matrix of $MA,$ and can be regarded as an element of  $GL(2,Z)$ (see \cite{Sak} or \cite{GonPenVie04}  
 for further details). More precisely   the question about the Borsuk-Ulam  property  was completely  solved for all matrices $A$ of the form 
 $A = \left[\begin{array}{cc}
			1 & n \\
			0 & 1 \\
		\end{array}\right],$ $n\geq 0$ and all possible 
         free involutions over  $S^1$.   The two main goals of this work are to determine for each of the remaining exceptional    matrices  $A\in GL(2,\mathbb{Z})$ :\\ 
		i)    all  the free involutions over $S^1$ 
        %the homotopy class of  self-maps over $S^1$ of the fiber bundles $\mathcal{MA}$  
        and    compute the  {\it parametrized braids groups of the fiber bundles   $\mathcal{MA}$ on 2-strings} (ordered and unordered) where $\mathcal{MA}$ admits a free involution over  $S^1$
        %for $A$   fiber bundles having $MA$ as total space and $S^1$ as base, 
        and ;\\
		ii) second  
		%to  solve the question about the  Borsuk-Ulam property for all possible  involutions.  
		determine the homotopy classes of self 
         maps on $MA$ over  $S^1$ that has  the Borsuk--Ulam property with respect to any free involution $\tau$ 
         over  $S^1$.
		The first results 
		are used to solve the second results, and they   are interesting in its own right.

%  The projection map $p: MA \longrightarrow S^{1}$ is given by $p(<(x,y),t>) = <t> \in I/0 \sim 1 = S^{1}.$ For more details see \cite[Page 7]{GonPenVie04}. to  be of the form  $M_1=M_2$  and the fibration
% which includes the torus bundles over $S^1$ with fibre  the torus. More precisely for fibre bundles of the form 

%certain surfaces{\it The Borsuk-Ulam property for homotopy classes on bundles, parametrized braids groups and applications for surfaces bundles}, Topology and Its Applications 359, p. 109081, (2025).
%First we show that the problem of 
 %decide if a homotopy class of fiber-preserving map $f\in [M_1, M_2]_{S^1}$ has the Borsuk-Ulam property is equivalent   of an algebraic problem involving a diagram with the fundamental groups of various spaces.  Then we make some calculation when $S_1=S_2$ is the torus  and $M_1=M_2$ denoted by $M_A$ for $A\in GL(2,Z)$.
 % for various bundles and fiber-preserving involutions  $\tau$. 
 %We determine the homotopy classes of fiber-preserving maps on $MA$ that posses the Borsuk--Ulam property with 
%respect to each fiber-preserving free involution $\tau$ in $MA,$ where $A$ is an exceptional matrix. 

\begingroup%Localising the change to `thefootnote'.
\renewcommand{\thefootnote}{}%Removing the footnote symbol.
\footnotetext{Key words: Borsuk-Ulam theorem, braid groups, fiber bundle,  maps over $B$.}
\endgroup

       %         \end{abstract}

\maketitle

\noindent

%%%%%%%%%%%%%%%%%%%%%%%%%%%%%%%%%%%%%%%%%%%%%%%%%%%%%%%%%%%%%%%%%%%%%%%%%%%%%%%%%%%%%%%%%%%%%%%%%%%%%%%%%%%%%%%%%%%%%%%%%%%%%%%%%%%%%%%
% INTRODUCTION
%%%%%%%%%%%%%%%%%%%%%%%%%%%%%%%%%%%%%%%%%%%%%%%%%%%%%%%%%%%%%%%%%%%%%%%%%%%%%%%%%%%%%%%%%%%%%%%%%%%%%%%%%%%%%%%%%%%%%%%%%%%%%%%%%%%%%%%

%A natural generalization is to study the Borsuk-Ulam  property in the setting of  maps  over $B$, that is, given a fiber bundle $F \to M \stackrel{p}{\to} B,$ a fiber-preserving map $f: M \to M,$ over $B,$ and $\tau$ a fiber-preserving free involution on $M,$ we would like to know when a given homotopy class $\delta,$ over $B,$ has the Borsuk-Ulam property with respect to $\tau.$ The focus of this paper is to study this problem in the case where $B$ is the circle and $F$ is the torus. 
  The main result of this work is Theorem \ref{main-theorem-22}.  It says that    for each fiber bundle  
  $\mathcal{MA}$, where $A$ is an exceptional matrix described above, and for each freee involution over  $S^1$ which are all the homotopy classes of maps over $S^1$ that have the Borsuk-Ulam property. To exemplify the type of result provided by the main theorem we state below 
  a result which is contained in the main result have.

  {\it Theorem:  Let  $\mathcal{MA}$ be the fiber bundle 
  for  the matriz $A = \left[\begin{array}{cc}
	1 & 0 \\
	0 & -1 \\
\end{array}\right].$

%  \begin{enumerate} \item  
Given a homotopy class $\delta=[f]\in[MA,0;MA,0]_{S^1}$ we have that 
%Proposition \ref{GonPenVie04-theorem1} implies that the matrix of 
the homomorphism $f_{\#}: \pi_{1}(MA,0) \to \pi_{1}(MA,0)$ 
%induced by $f$ 
%on the fiber commutes with $A$. Hence it is diagonal, and we may write
is given by  
$f_{\#}(\alpha)=\alpha^r$, $f_{\#}(\beta)=\beta^t$, and $f_{\#}(c)=\alpha^u\beta^v c$.
There are exactly three involutions over $S^{1}$ free involutions on $MA$, denoted by $\tau_{15}$, $\tau_{16}$, and $\tau_{17}$. We have
$MA_{\tau_{15}}\simeq MA$, $MA_{\tau_{16}}\simeq MA$, and $MA_{\tau_{17}}\simeq MB$, where
$B=\left[\begin{array}{cc}1&1\\0&-1\end{array}\right]$.
\begin{enumerate}
	\item[\bfseries (4.1)]  $\delta$ has the Borsuk-Ulam property  with respect to 
    $\tau_{15}$  if and only if $r$ is even.
    
    	\item[\bfseries (4.2)] $\delta$ does not have the Borsuk--Ulam property with respect to $\tau_{16}$.
	\item[\bfseries (4.3)] $\delta$   does not have the Borsuk-Ulam property with respect to  $\tau_{17}$.
\end{enumerate}}
	%\end{enumerate}
	
	\noindent   Here $f_{\#}$ is the homomorphism induced by $f$ on the fundamental group of $MA$.

    This work contains three  sections besides this one. 
In section 2 we recall the definition of the bundles 
$\mathcal{MA}$ and  we determine all classes of free involutions of $MA$ which are over  $S^1$. The main result is Theorem 9. In section 3  we compute the 
ordered and   unordered fiber  braids for $MA$ which is the fundamental group of   the ordered and unordered fibeer configuration space of $MA$. The results are Proposition 18. In section 4 we proof the main result whoch is the main theorem, Theorem 23. In the appendix we provide a convenient   presentation of groups calculate in section 3, which are convinient to perform the calculations.

{\bf Acknowledgements: } {\it The work presented in this article was completed during the second author's postdoctoral fellowship at the Department of Mathematics of the Federal University of São Carlos (UFSCar), under project No. 23112.000998/2026-28. The first author is partially supported by Projeto Tem\'atico ''Topologia Alg\'ebrica, Geom\' etrica e Diferencial”, no.  22/16455-6.}

{\section{Torus bundle over $S^{1}$ and free involutions}\label{preliminary}

%%%%%%%%%%%%%%%%%%%%%%%%%%%%%%%%%%%%%%%%%%%%%%%%%%%%%%%%%%%%%%%%%%%%%%%%%%%%%%%%%%%%%%%%%%%%%%%%%%%%%%%%%%%%%%%%%%%%%%%%%%%
%%%%%%%%%%%%%%%%%%%%%%%%%%%%%%%%%%%%%%%%%%%%%%%%%%%%%%%%%%%%%%%%%%%%%%%%%%%%%%%%%%%%%%%%%%%%%%%%%%%%%%%%%%%%%%%%
	
Let $T$, the torus,  be defined as the quotient space $ {\mathbb{R} \times \mathbb{R}}/{\mathbb{Z} \times \mathbb{Z}} $. We denote by $(x, y)$ the elements of  $\mathbb{R} \times \mathbb{R}$ and by $[(x,y)]$ the elements in T. Sometimes we write the element $[(x,y)]$ only as $(x,y).$
Let $$MA = \frac{T \times [0,1]}{([(x,y)],0) \sim (\left[A \left(^{x}_{y} \right) \right],1)}$$ be the quotient space, where $A$ is a homeomorphism of $T$ induced by an operator in $\mathbb{R}^{2}$ that preserves $ \mathbb{Z} \times \mathbb{Z}$. 
The space $MA$ is the total space of a  fiber bundle over the circle $S^{1}$ where the fiber is the torus
and the projection map $p: MA \longrightarrow S^{1}$ is given by $p(<(x,y),t>) = <t> \in I/0 \sim 1 = S^{1}.$ $A$ is called the monodromy matrix of $MA$.   For more details see \cite[Page 7]{GonPenVie04}.
Let $s_{0}: S^{1} \longrightarrow MA$ be given by $s_{0}(<t>) = <(0, 0),t>.$ This is a section of the fiber bundle $p: MA \longrightarrow S^{1}.$ 
%\textcolor{red}{\{!D!13Oct-2026\} \it Notation: 
Denote by   $\mathcal{MA}:=T\to  MA\stackrel{p} \to S^1$ such fiber bundle.  }

 We are interested in the  classification of  free involutions on the fiber bundles  $\mathcal{MA}$ which are over  $S^1$  for certain  matrices $A\in Gl(2,\mathbb{Z})$.
Let us recall the classification of the spaces $MA$ following  \cite{Sak}.

\begin{definition}
Let $A$ be a matrix in $GL(2, \mathbb{Z}).$ $A$ is called {\it exceptional,} if one of the following conditions is satisfied.

(i) $det(A) = 1$ and $|tr(A)| \leq 2.$

(ii) $det(A) = -1$ and $tr(A) = 0.$ 

$A$ is called {\it Anosov,} if $A$ is not exceptional.
\end{definition}

\begin{lemma}\cite[Lemma 1.4]{Sak}\label{matrix-exceptional}   
%\ref{matrix-exceptional}
If $A$ is exceptional then it is conjugate to one and only one of the following matrices
$$\left[\begin{array}{cc}
0 & -1 \\
1 & 0 \\
\end{array}\right], \,\,\, 
\pm \left[\begin{array}{cc}
0 & -1 \\
1 & 1 \\
\end{array}\right], \,\,\,      
\pm \left[\begin{array}{cc}
1 & n \\
0 & 1 \\
\end{array}\right] \, (n \geq 0), \,\,\,
\left[\begin{array}{cc}
1 & 0 \\
0 & -1 \\
\end{array}\right], \,\,\,
 \left[\begin{array}{cc}
1 & 1 \\
0 & -1 \\
\end{array}\right].
$$
\end{lemma}

%If $\beta_{1}(MA)$ is the first Betti number of $MA$, \textcolor{green}{  excluding $A = \left[\begin{array}{cc}
%		1 & n \\
%		0 & 1 \\
%	\end{array}\right],$ $n \geq 0,$   we have that  the matrices $\left[\begin{array}{cc}
%1 & 0 \\
%0 & -1 \\
%\end{array}\right]$
%and $\left[\begin{array}{cc}
%1 & 1 \\
%0 & -1 \\
%\end{array}\right]$  are the only   exceptional ones, so given   in the Lemma \ref{matrix-exceptional},  for which
%$\beta_{1}(MA) > 1$. In fact   it is straightforward to see that for these matrices we have $\beta_{1}(MA)=2$.}
%

In this work we consider  the torus bundles $\mathcal{MA},$ which admit free involution over $S^1$,  
where $A$ is one exceptional matrix, and $A$ is not of the form  $\left[\begin{array}{cc}
		1 & n \\
		0 & 1 \\
	\end{array}\right],$ $n \geq 0,$ since this case was studied in  \cite{GonLaaSil25}. 

    \subsection{Free involutions over $S^1$   }

%\textcolor{red}{Observe that we are in fact interested in the set of equivalent classes of free involutions. 
 %   Most of the time we use the term one involution to refer 
 %   to an equivalent  class  of involutions. This will cause no %harm since the Borsuk-Ulam property depends only in the %equivalent class.  From one class of free involutions potentially one could get two
%    free involutions over $S^1$.
    
	Our computations of the equivalent classes of fiber-preserving free involutions over  $S^1$ (often referred as  
    fiber-preserving free involutions over $S^1$  breaks into two cases, the case where the first Betti number of $MA$ is grater than 1 and the case where the first Betti number of $MA$ is equal to 1. 
  %  Let $N_1, N_2 $ be the flat $3$-manifolds which belong to the flat %geometry given in \cite{BaGoHa}. 

%Furt

\begin{lemma}\cite[Remark 7.2]{Sak}\label{Involution-Sakuma} (i)
Let $\mathcal{MA}$ be a torus fiber bundle whose matrix $A$ is exceptional and it is conjugate to neither $\left[\begin{array}{cc}
1 & 0 \\
0 & -1 \\
\end{array}\right]$
nor $\left[\begin{array}{cc}
1 & 1 \\
0 & -1 \\
\end{array}\right].$  
Then any involution on $MA$ is equivalent to a fiber-preserving involution.\\
(ii) If $\mathcal{MA}$ is a torus fiber bundle with $\left[\begin{array}{cc}
1 & 0 \\
0 & -1 \\
\end{array}\right]$
or $\left[\begin{array}{cc}
1 & 1 \\
0 & -1 \\
\end{array}\right],$   
then from, Remark 7.2 of \cite{Sak}, there is an involution on $MA$ which is not equivalent to a fiber-preserving  free involution.

\end{lemma}
 
 For $A$ under the hypothesis  of the Lemma \ref{Involution-Sakuma} (i),  in fact the free involutions over $S^1$ are given in \cite{Sak}, and we make this precise in the next theorem.  Let $N_1, N_2 $ be the flat $3$-manifolds which belong to the flat geometry given in \cite{BaGoHa}. 

\begin{lemma}\label{lemexcextra}  For $A=\left[\begin{array}{cc} 
1 & 0 \\
0 & -1 \\
\end{array}\right]$
we have that $\pi_1(MA)\simeq \pi_1(N_1)$ and an isomorphism is given by $\alpha\mapsto h$, $\beta\mapsto v_2v_1$, $c \mapsto v_1$.   
Similarly,    for $A=\left[\begin{array}{cc} 
1 & 1 \\
0 & -1 \\
\end{array}\right]$  
we have that $\pi_1(MA)\simeq \pi_1(N_2)$ and an isomorphism is given by 
%$\alpha\mapsto v_1v_2$, $\beta\mapsto h$, $c \mapsto v_2^{-1}$
$\alpha\mapsto h$, $\beta\mapsto v_1v_2$, $c \mapsto v_2^{-1}$
\end{lemma}
\begin{proof} It is straightforward to verify that given maps between the set of generators satisfy the relations of the group, so   we leave the verification to the reader. So we obtain a homomorphism between the groups in each case. These homomorphisms when restricted to the subgroup $\mathbb{Z}+\mathbb{Z}$ is clearly an isomorphism, and the induced homomorphism on the quotient, which is isomorphism to $\mathbb{Z}$ is also
an isomorphism. So the result  follows.
\end{proof}
%Furt

\begin{remark}\label{flat} From the lemma above follows that for 
$A=\left[\begin{array}{cc} 
1 & 0 \\
0 & -1 \\
\end{array}\right]$ the two three manifolds  $MA$ and $N_1$ are homeomorphic.  
Similarly 
for
$A=\left[\begin{array}{cc}
1 & 1 \\
0 & -1 \\
\end{array}\right]$
%$A=\left[\begin{array}{cc} 
%1 & 1 \\
%0 & -1 \\ 
the two three manifolds  $MA$ and $N_2$ are homeomorphic. Further, the homeomorphisms    provide a structure of a torus bundle over $S^1$ for the spaces  $N_1,N_2$.  This is not the case for all the flat manifold. Notable  for  $N_3$ and $N_4$.   
 \end{remark}

\begin{lemma}
In the case of
$A=\left[\begin{array}{cc}
1 & 1 \\
0 & -1
\end{array}\right],$
$MA$ admits only one class of free involution, represented by an involution
$\tau_{18}$ over $S^1$. We have $MA_{\tau_{18}}\simeq MB_{18}$, where
$B_{18}=\left[\begin{array}{cc}
1 & 0 \\
0 & -1
\end{array}\right]$.
\end{lemma}
\begin{proof}
The uniqueness follows from \cite[Theorem 4 G]{BaGoHa}. A representative is
\[
\tau_{18}(<[(x,y)],t>)=<[(x+\tfrac12,y)],t>.
\]
This is a free involution over $S^1$, and its quotient is identified with
$MB_{18}$ by the double covering
$q(<[(x,y)],t>)=<[(2x+y,y)],t>$, which preserves the projection onto $S^1$.
\end{proof}

%from \cite{BaGoHa}  that $MA$ admits only one class of free involution, so from   above there is no a fibre-preserving free involution.

%But we have a classification of 
%the classes of free involutions on  $M_A$ for $A$ as above. So we will determine the ones which admit a representative which is fibre preserving.  

%In the case of 
% $A=\left[\begin{array}{cc} 
%1 & 1 \\
%0 & -1 \\
%\end{array}\right],$   it is known from \cite{BaGoHa}  that $MA$ admits only one class of free involution, so from   above there is no a fibre-preserving free involution.    Hence   the question about the Borsuk-Ulam property does not apply.   
%\end{remark}

In order to study the  fibre-preserving free   involutions on $\mathcal{MA}$  over  $S^1$  for $A=\left[\begin{array}{cc} 
1 & 0 \\
0 & -1 \\
\end{array}\right]$ 
%and   
 % $\left[\begin{array}{cc} 
%1 & 1 \\
%0 & -1 \\
%\end{array}\right]$,
we will make use of all free involutions on $MA$, which in turn can be identified as the free involutions on $N_1$ as result of Remark \ref{flat}. 
%we will identify   the manifold $MA$    with the %manifold $N_1$ and  $N_2$, respectively, given in  
%\cite{BaGoHa}.  

%\textcolor{red}{\{!W! Oct 06 Transformei o lema abaixo numa proposicao que segue com uma sugestão de prova\}!D! Concordo }

\begin{proposition} \label{propositionexcextra}  For $A=\left[\begin{array}{cc} 
1 & 0 \\
0 & -1 \\
\end{array}\right]$ there are exactly 3 classes of free involutions on $MA$ which are over $S^1$ such that for each free involution $\tau$ the fiber map$p:MA\to S^1$, factors through the quotient $MA/\tau$ by a fiber map $\bar p:MA/\tau\to S^1$ which is  a torus bundle over  $S^1$.  
%we have that $\pi_1(MA)\simeq \pi_1(N_1)$ and an %isomorphism is given by $\alpha\mapsto v_1v_2$, $\beta\mapsto h$, $c \mapsto v_2^{-1}$.
%Similarly,    for $A=\left[\begin{array}{cc} 
%1 & 1 \\
%0 & -1 \\
%\end{array}\right]$  
%we have that $\pi_1(MA)\simeq \pi_1(N_2)$ and an %isomorphism is given by $\alpha\mapsto v_1v_2$, $
%\beta\mapsto h$, $c \mapsto v_2^{-1}$.\\
a)  Two of these 3 classes  are the deck transformation of the   two 2-fold coverings of $N_1$ having as covering  space $N_1$.  The double covering are 
%given by the homomorphisms  
%denoted by $\varphi_4'$ and $\varphi_6'$ the homomorphisms $\pi_1(MA)\to %\mathbb{Z}_2$ which 
determined by  homomorphisms $\pi_1(MA)\to \mathbb{Z}_2$,  
denoted by $\varphi_4'$ and $\varphi_6'$,  defined as follows. 
  Under the identification 
$\pi_1(MA)\simeq \pi_1(N_1)$ we have that the correspondent homomorphisms are $\varphi_4':= \alpha\mapsto 0$, $\beta\mapsto 1$, $c \mapsto 0$ and 
$\varphi_6':= \alpha\mapsto 1$, $\beta\mapsto 0$, $c \mapsto 0$.
 The third class of involution  is the deck transformation of the   two 2-fold coverings of $N_2$ having as covering  space $N_1$, where the double covering is 
determined by  a homomorphism $\pi_1(N_2)\to \mathbb{Z}_2$,  
denoted by $\varphi_2'$,  defined as follows.
% the deck transformation of  the  double covering of $N_2$ which is %homeomorphic to $N_1$ and denotes
 %n the class given by the homomorphisms 
 %by  $\varphi_2'$      the homomorphism $\pi_1(N_2)\to \mathbb{Z}_2$ which determines   this covering. 
 % : \pi_1(N_2) \to \mathbb{Z}_2$          . 
 Under the identification 
$\pi_1(MA)\simeq \pi_1(N_2)$ we have that the correspondent homomorphism is 
$\varphi_2':= \alpha\mapsto 1$, $\beta\mapsto 0$, $c \mapsto 0$. The free involutions given above 
% the double coverings are over $S^1$ and 
are in three different equivalent 
 classes of involutions. \\
 %In the class of the 3 free involutions  above one can take a representative %which is a fiber-preserving over  $S^1$.\\
b) Any other  equivalent class of free involution on $MA$  will have as quotient either $N_3$ or $N_4$. Neither of these two spaces can be the total space of a torus bundle over  $S^1$.
\end{proposition}
%does not admit  a representative which is simultaneously over  $S^1$ and the quotient is a torus bundle  over  $S^1$.\\
%such that , at most two of them provide as quotient the space $N_3$ and the other two provide as quotient space $N_4$. \\
%c) The two involutions having as quotient $N_3$ one of them is over $S^1$ and  under the identificatio  ??????????? the involution is given by the double covering defined by the homomorphism???. 
%d) The two involutions having as quotient $N_4$ one of them is over $S^1$ and  under the identificatio  ??????????? the involution is given by the double covering defined by the homomorphism???. 

 \begin{proof} There are  $7$ classes of free involutions by  \cite{BaGoHa}. Following the notation of \cite{BaGoHa} the three involutions corresponding to the coverings determined by
$\varphi_6'$, $\varphi_4'$ and $\varphi_2'$ may be represented, respectively, by
$$
\tau_{15}(<(x,y),t>)=<\left(x+\frac12,y\right),t>,
$$
$$
\tau_{16}(<(x,y),t>)=<\left(x,y+\frac12\right),t>,
$$
and
$$
\tau_{17}(<(x,y),t>)=<\left(x+\frac12,y+\frac12\right),t>.
$$
Since $A\equiv I\pmod 2$, these maps are well defined on $MA$. They are free involutions and, since
$$
p\circ\tau_i(<(x,y),t>)=<t>=p(<(x,y),t>),
$$
for $i=15,16,17$, they are involutions over $S^1$.

It remains to distinguish the three equivalence classes. Put
$Q_i=MA/\langle\tau_i\rangle$ and let
$\chi_i:\pi_1(Q_i)\to\mathbb Z_2$ classify the corresponding double covering.
Write $Z(G)$ for the center of a group $G$. For $i=6,4$, the quotient
$Q_i$ is a torus bundle with monodromy
$A=\left(\begin{smallmatrix}1&0\\0&-1\end{smallmatrix}\right)$.
Here a lattice is the discrete subgroup of $\mathbb R^2$ generated
by two linearly independent vectors; the quotient torus is
$\mathbb R^2$ modulo this subgroup. Using the lattice bases
$((\frac12,0),(0,1))$ and $((1,0),(0,\frac12))$,
respectively, gives
\[
\pi_1(Q_i)=\langle a_i,b_i,c_i\mid [a_i,b_i]=1,\
c_i a_i c_i^{-1}=a_i,\ c_i b_i c_i^{-1}=b_i^{-1}\rangle.
\]
In both cases $Z(\pi_1(Q_i))=\langle a_i,c_i^2\rangle$.
Indeed, an element $a_i^p b_i^q c_i^k$ commutes with $b_i$ only if
$k$ is even, and then it commutes with $c_i$ only if $q=0$.
The covering homomorphisms satisfy
$\chi_6(a_6)=1$, $\chi_6(c_6)=0$, whereas
$\chi_4(a_4)=\chi_4(c_4)=0$ (and $\chi_4(b_4)=1$).
Thus $\chi_6$ is nontrivial on the center, while $\chi_4$ vanishes
there; consequently the corresponding coverings are not equivalent.
Finally, the quotient $Q_2$ has monodromy
$\left(\begin{smallmatrix}1&1\\0&-1\end{smallmatrix}\right)$
with respect to the lattice basis $((1,0),(\frac12,\frac12))$.
Taking abelianizations yields
\[
H_1(Q_6;\mathbb Z)\cong H_1(Q_4;\mathbb Z)
\cong\mathbb Z^2\oplus\mathbb Z_2,
\qquad H_1(Q_2;\mathbb Z)\cong\mathbb Z^2.
\]
Hence $\tau_2$ is equivalent to neither $\tau_4$ nor $\tau_6$, and the
three involutions represent distinct classes over $S^1$.
 \end{proof}
 
 \begin{remark} In fact the space $MA$  defined  in the proposition above, besides the  three classes of free involutions, at admit 4 more classes of free involutions. Two of them have quotient $N_3$ and the other 2 have as quotient $N_4$. For the two which have quotient $N_3$ one of them is over $S^1$ and the other not. Similarly for the other two where we replace $N_3$ by $N_4$.  Some of the cases above fits well in the study of the Borsuk-Ulam property for  Klein bottle bundles over $S^1$.    
  \end{remark}

 Now we are in position to describe all fibre-preserving free involutions for all spaces $MA$ under considerations.

%%%%%%%%%%%%%%%%%%%%%%%%

\begin{theorem} \label{classification-involutions-2}
%Let $MA$ be a fiber bundle that admits a free involution over 
%$S^1$. If $A$ is an exceptional matrix 
%and  $\beta_1(MA) = 1$ then $A^{\pm 1}$ is conjugate to one of ˆmatrices below. 
Let \(A\in\mathrm{GL}(2,\mathbb Z)\) be exceptional, and exclude the conjugacy classes of the matrix $A = \left[\begin{array}{cc}
		1 & n \\
		0 & 1 \\
	\end{array}\right]$, \(n\geq 0\), treated in \cite{GonLaaSil25}. There exists a free involution $\tau$ on $MA$ over $S^1$ for which the induced projection $ MA_{\tau} \to S^1$ is a torus bundle if and only if $A$ is conjugate to one of the matrices
$$ \left[\begin{array}{cc}
		-1 & n \\
		0 & -1 \\
	\end{array}\right],\qquad
 \left[\begin{array}{cc}
		0 & -1 \\
		1 & 0 \\
	\end{array}\right],\qquad
 \left[\begin{array}{cc}
		1 & 0 \\
		0 & -1 \\
	\end{array}\right],\qquad
 \left[\begin{array}{cc}
        1 & 1 \\
        0 & -1
    \end{array}\right].
$$
For these representatives, the equivalence classes of such involutions and their orbit spaces are as follows.

\begin{enumerate}[(\bfseries 1)]
	
	\item  Let $A = \left[\begin{array}{cc}
		-1 & n \\
		0 & -1 \\
	\end{array}\right]$ with $n \leq 0.$ Suppose $n \neq 0.$

	\begin{enumerate}
		
		\item[(1.1)] If $n$ is odd, then $MA$ has just one free involution, $\tau_{10},$ where $MA_{\tau_{10}} \simeq MB_{10},$ with 
		$B_{10} = \left[\begin{array}{cc}
			-1 & 2n \\
			0 & -1 \\
		\end{array}\right].$ Hence we have exactly one over $S^{1}$ free involution, $\tau_{10}$. 
		
		\	
		
		\item[(1.2)] If $n$ is even, then there are exactly two free involutions over $S^{1}$, denoted by $\tau_{11}$ and $\tau_{12}$. We have $MA_{\tau_i}\simeq MB_i$, for $i=11,12$, where
		$B_{11} = \left[\begin{array}{cc}
			-1 & 2n \\
			0 & -1 \\
		\end{array}\right]$
		and
		$B_{12} = \left[\begin{array}{cc}
			-1 & n/2 \\
			0 & -1 \\
		\end{array}\right].$

	\end{enumerate}

	\item If $A = \left[\begin{array}{cc}
		-1 & 0 \\
		0 & -1 \\
	\end{array}\right]$ then there is exactly one free involution over $S^{1}$, denoted by $\tau_{13}$. We have $MA_{\tau_{13}} \simeq MB_{13},$ where
	$B_{13} = \left[\begin{array}{cc}
		-1 & 0 \\
		0 & -1 \\
	\end{array}\right].$

 \item If $A = \left[\begin{array}{cc}
 	0 & -1 \\
 	1 & 0 \\
 \end{array}\right]$ then there is exactly one free involution over $S^{1}$ on $MA$, denoted by $\tau_{14}$. We have $MA_{\tau_{14}} \simeq MA.$ 
 %where
 %$B_{14} = \left[\begin{array}{cc}
% 	-1 & 0 \\
 %	2 & -1 \\
% \end{array}\right].$ 
Hence we have exactly one over $S^{1}$ free involution,  $\tau_{14}$. 
   
\item If $A = \left[\begin{array}{cc}
	1 & 0 \\
	0 & -1 \\
\end{array}\right]$ then there are exactly three free involutions over $S^{1}$ on $MA$, denoted by $\tau_{15}$, $\tau_{16}$, and $\tau_{17},$ 
such that the induced projection $\bar p: MA/\tau \to S^1$  is also a torus bundle over $S^1$. 
We have $MA_{\tau_{15}} \simeq MA,$ 
%where the double covering is given by the homomorphism $\varphi: \pi_1(MA) \to \mathbb{Z}_2$ is given by    
$MA_{\tau_{16}} \simeq MA$  and   $MA_{\tau_{17}} \simeq MB$ for  $B= \left[\begin{array}{cc}
	1 & 1 \\
	0 & -1 \\
\end{array}\right]$. 
Hence we have exactly three free involutions over $S^{1}$, $\tau_{15}$, $\tau_{16}$ and $\tau_{17}$.

\item If $A=\left[\begin{array}{cc}
1 & 1 \\
0 & -1
\end{array}\right]$ then there is exactly one free involution over $S^1$
on $MA$, denoted by $\tau_{18}$. We have $MA_{\tau_{18}}\simeq MB_{18}$,
where $B_{18}=\left[\begin{array}{cc}
1 & 0 \\
0 & -1
\end{array}\right]$.

\end{enumerate}	
\end{theorem}
\begin{proof}
The classification of involutions on $MA$ follows from \cite[Theorem IV]{Sak}. The presentation of $MA_{\tau_j},$ $10 \leq j \leq 18,$ follows from the Reidemeister--Schreier method, and \cite{BarGonVen}. \textcolor{black}{The cases of items (4) and (5) follow from \cite{BaGoHa}, \cite{Sak} and Lemma \ref{lemexcextra}.}
\end{proof}

\begin{remark}  If $A$ is one of the matrices
\[
\left[\begin{array}{cc}
0 & 1 \\
-1 & -1
\end{array}\right],\qquad
\left[\begin{array}{cc}
0 & -1 \\
1 & 1
\end{array}\right],
\]
then, by \cite[Theorem IV]{Sak}, $MA$ does not admit a free involution over $S^{1}$.
\end{remark}

\section{Calculation of $P_2(MA)_{S^1}=\pi_{1}(MA \times_{S^{1}} MA-\Delta,(<x_{1},0>,<x_{2},0>)) $ and  $B_2(MA)_{S^1}$}	\label{section-presentations}

%\textcolor{red}{This first part can be removes since it already appears in the paper TA} 

Let $A: T \longrightarrow T $ be a homeomorphism and $x_{1} =[0,0] \in T.$ We denote $x_{2} = [q, q]$ for $q $ small. 
From~\cite[Lemma 6.4]{Vick} we can suppose $A(x_{1}) = x_{1}.$

We will define an explicit set of generators for $\pi_{1}(T).$ For this we start by choosing a set of elements of $\pi_{1}(T-x)$ which will also be used to compute $\pi_{1}(MA \times_{S^{1}} MA-\Delta,(<x_{1},0>,<x_{2},0>)).$ Let $\rho_{11}, \rho_{12},$ $B=B_{12}$ and $\rho_{21}, \rho_{22},$ be the elements of $\pi_{1}(T -x_{2},x_{1})$ and $\pi_{1}(T-x_{1},x_{2})$, as defined in \cite{FadHus}, respectively. By abuse of notation denote also $\rho_{ij}$ by the image of the $\rho_{ij}$ under the map induced by the inclusion $T-x \hookrightarrow T.$

We consider the presentations $\pi_{1}(T,x_{1}) = <\rho_{11}^{-1}, \rho_{12}| \rho_{11}^{-1}\rho_{12}\rho_{11}\rho_{12}^{-1}=1>,$ and  following \cite{GonLaaSil25} we have 
$\pi_{1}(MA,<x_{1},0>)$ $ = <\alpha, \beta,c| \alpha \beta \alpha^{-1} \beta^{-1} = 1, c\alpha c^{-1} = \alpha^{a_{1}}\beta^{a_{2}}, 
c \beta c^{-1} = \alpha^{a_{3}}\beta^{a_{4}}>,$ where $\alpha = <\rho_{11}^{-1},0>,$ $\beta = <\rho_{12},0>,$ $c = <x_{1},t>$ 
and the matrix of homeomorphism $A$ given by;
$$ A = { \left[ \begin{array}{cc} a_{1} & a_{3} \\ a_{2} & a_{4} \\ \end{array} \right]} .$$
We denote $\tilde{c}: I \to MA \times_{S^{1}} MA -\Delta $ the element given by $\tilde{c} = (c, <r(t),t>),$ where $r(t) 
= (1-t)x_{2}+tA(x_{2})$ if $A(x_2) \neq - x_2;$ otherwise it is an arc which runs counterclockwise around the origin from $x_2$ to $-x_2.$ 
Here, sometimes we denote a loop and its class in the fundamental group by the same symbol.
 
In order to compute   to compute     $P_2(MA)_{S^1}$ and  $B_2(MA)_{S^1}$ for our matrices in question, we use the following  results obtained promptly from  
\cite{GonLaaSil25}:

\begin{theorem} \label{presentation-P_{2}(MA_{S^{1}})} 
The following is a presentation of $\pi_{1}(MA \times_{S^{1}} MA-\Delta,(<x_{1},0>,<x_{2},0>))$:

\noindent generators: $\rho_{11}, \rho_{12}, \rho_{21}, \rho_{22}, \tilde{c}, B$

\noindent relations: The relations of $P_{2}(T),$ 
 
\noindent $\tilde{c} \rho_{ij} \tilde{c}^{-1} = W_{ij}, \,\, i,j =1,2,$ where each $W_{ij},$ $i,j=1,2$ is a word in $\rho_{kl}, \, k,l \in 
\{1,2\}.$
	
\end{theorem}	

% 
%Since $\pi_{1}(S^{1},<0>) \simeq \mathbb{Z}$ then the second sequence in the Diagram \ref{diag-fiber-bundle-induced-2} splits. Thus  
%$B_{2}(MA_{S^{1}})$ is isomorphic to the semidirect product $ B_{2}(T) \rtimes \pi_{1}(S^{1}).$ From \cite[Chap.13, Theorem 1]{Joh}, there is a presentation;
\begin{theorem} \label{presentation-B_{2}(MA_{S^{1}})} 
The following is a presentation of $ \pi_{1}(\frac{MA \times_{S^{1}} MA-\Delta}{\tau^{'}}, ([<x_{1},0>,<x_{2},0>]))$:

\noindent generators: $\rho_{11}, \rho_{12}, \rho_{21}, \rho_{22}, \bar{c}, \sigma, B,$
where $\bar{c} = {p_{\tau^{'}}}(\tilde{c}).$

\noindent relations: The relations of $B_{2}(T),$ 
 
\noindent $\bar{c} \rho_{ij} \bar{c}^{-1} = \overline{W}_{ij}, \,\, i,j =1,2,$ where each $\overline{W}_{ij},$ $i,j=1,2$ is a word in $B_{2}(T),$
	
\noindent $ \bar{c} \sigma \bar{c}^{-1} = \sigma^{det(A)} $  where $det(A) = \pm 1 $ is the determinant of $A.$
  %$$ \bar{c} \sigma \bar{c}^{-1} = \overline{W}(\sigma), $ where $\overline{W}(\sigma)$ is a word in $B_{2}(T).$  
	
\end{theorem}

\begin{remark}
From \cite[Section 3]{GonGuaLaa1} we have $\sigma \rho_{1k} \sigma^{-1} = \rho_{2k},$ for all $k \in \{ 1,2 \}$ and 
$\sigma^{2} = B = [\rho_{11}, \rho_{12}^{-1}].$ Thus,   presentation for $P_{2}(MA_{S^{1}})$ and $B_{2}(MA_{S^{1}})$    
follow immediately         from     
%by Theorem \ref{conjugation-sigma}, for given a presentation to 
%$P_{2}(MA_{S^{1}})$ and $B_{2}(MA_{S^{1}}),$ that is, to prove Theorems \ref{presentation-P_{2}(MA_{S^{1}})} and 
%\ref{presentation-B_{2}(MA_{S^{1}})} is enough to find
the conjugations 
$\tilde{c} \rho_{11} \tilde{c}^{-1}$ and $\tilde{c} \rho_{12} \tilde{c}^{-1}.$
\end{remark}

%%%%%%%%%%%%%%%%%%%%%%%%%%%%%%%%%%%%%%%%%%%%%%%%%%%%%%%%%%%
%%%%%%%%%%%%%%%%%%%%%%%%%%%%%%%%%%%%%%%%%%%%%%%%%%%%%%%%%%%%(Particular presentation of P_{2}(MA_{S^{1}}) and B_{2}(MA_{S^{1}}))

\subsection{The groups  $P_{2}(MA)_{S^{1}}$ and $B_{2}(MA)_{S^{1}}$} \label{subsection-presentation}

In this subsection we consider the particular cases of homeomorphisms on torus $A: T \longrightarrow T,$ where $[A_{\#}]$ is an exceptional matrix as in Lemma \ref{matrix-exceptional}. In each case we will give the presentation of $P_{2}(MA_{S^{1}})$ and $B_{2}(MA_{S^{1}}).$    
 
\begin{proposition} \label{presentation-P_{2}(MA_{S^{1}})-Sakuma} 
A presentation of $P_{2}(MA_{S^{1}})$ is given by:

\noindent generators: $\rho_{11}, \rho_{12}, \rho_{21}, \rho_{22}, \tilde{c}, B$

\noindent relations: The relations of $P_{2}(T)$ and

\begin{enumerate}[(1)]
	
	%\item $\tilde{c} \rho_{k1} \tilde{c}^{-1} = \rho_{k1},$ \,\,\,\,\,\, $\tilde{c} \rho_{k2} \tilde{c}^{-1} = \rho_{k1}^{-n} \rho_{k2}, 
	%\,\,\,\, k =1,2,$  \,\, if $A = { \left[ \begin{array}{cc} 1 & n \\ 0 & 1 \\ \end{array} \right]}, \, n \geq 0. $  
	
	\item $\tilde{c} \rho_{k1} \tilde{c}^{-1} = B \rho_{k1}^{-1},$ \,\,\,\,\,\, $\tilde{c} \rho_{k2} \tilde{c}^{-1} = B \rho_{k2}^{-1} \rho_{k1}^{-n} , \,\,\,\, k =1,2,$  \,\, if $A = { \left[ \begin{array}{cc} -1 & n \\ 0 & -1 \\ \end{array} \right]}, \, n \leq 0.$
	
	\item $\tilde{c} \rho_{k1} \tilde{c}^{-1} = \rho_{k1} \rho_{k2}^{-1} \rho_{k1}^{-1},$ \,\,\,\,\,\, $\tilde{c} \rho_{k2} \tilde{c}^{-1} = \rho_{k1} , \,\,\,\, k =1,2,$  \,\, 
	if $A = { \left[ \begin{array}{cc} 0 & -1 \\ 1 & 0 \\ \end{array} \right]}.$
	\item $\tilde{c} \rho_{k1} \tilde{c}^{-1} = \rho_{k2},$ \,\,\,\,\,\, $\tilde{c} \rho_{k2} \tilde{c}^{-1} = \rho_{k1}^{-1}\rho_{k2}^{-1} , \,\,\,\, k =1,2,$  \,\, if $A = { \left[ \begin{array}{cc} 0 & 1 \\ -1 & -1 \\ \end{array} \right]}.$
	
	\item  $\tilde{c} \rho_{k1} \tilde{c}^{-1} = \rho_{k1}B^{-1},$ \,\,\,\,\,\, $\tilde{c} \rho_{k2} \tilde{c}^{-1} = B\rho_{k2}^{-1}B^{-1} , \,\,\,\, k =1,2,$  \,\, if $A = { \left[ \begin{array}{cc}1 & 0 \\ 0 & -1 \\ \end{array} \right]}.$
	
    \item $\tilde c\rho_{k1}\tilde c^{-1} = B^{1-k} \rho_{k1}B^{k-2},$ \,\,\,\,\,\,  $\tilde c\rho_{k2}\tilde c^{-1} = B^{2-k} \rho_{k2}^{-1}\rho_{k1}^{-1}B^{k-2}$ , \,\,\,\, $k =1,2,$  \,\, if
    $A=\left[\begin{array}{cc}1&1\\0&-1\end{array}\right]$. 
\end{enumerate} 
\end{proposition}
\begin{proof}
For items $(1)$ and $(2)$ we can use the following argument; the inclusion $MA_{S^{1}}\backslash <(0,0)\times I> $ in the first coordinate of $F_{2}(MA_{S^{1}})$ is a fiberwise map over 
$S^1$. Therefore the calculation of the elements   $\tilde{c} \rho_{11} \tilde{c}^{-1},  \tilde{c} \rho_{12} \tilde{c}^{-1}$ is exactly the ones from the presentation of 
 $\pi_1(MA_{S^{1}}\backslash <(0,0)\times I>).$ So the result follows from   \cite[Theorem 2.2]{GonPenVie04}. For items $(3)$ and $(4)$ the proof is made in the analogous way to \cite[Theorem 2.2]{GonPenVie04}. 

Note that in \cite{GonPenVie04} was used generators for $\pi_1(MA_{S^{1}}\backslash <(0,0)\times I>)$ denoted by $e$ and $d.$ We have the relations $\rho_{11} = e^{-1}$ and $\rho_{12} = d$ as showed in  Figure 1 below. 
\begin{figure}[!htp]
	\centering
	\includegraphics[scale=0.4]{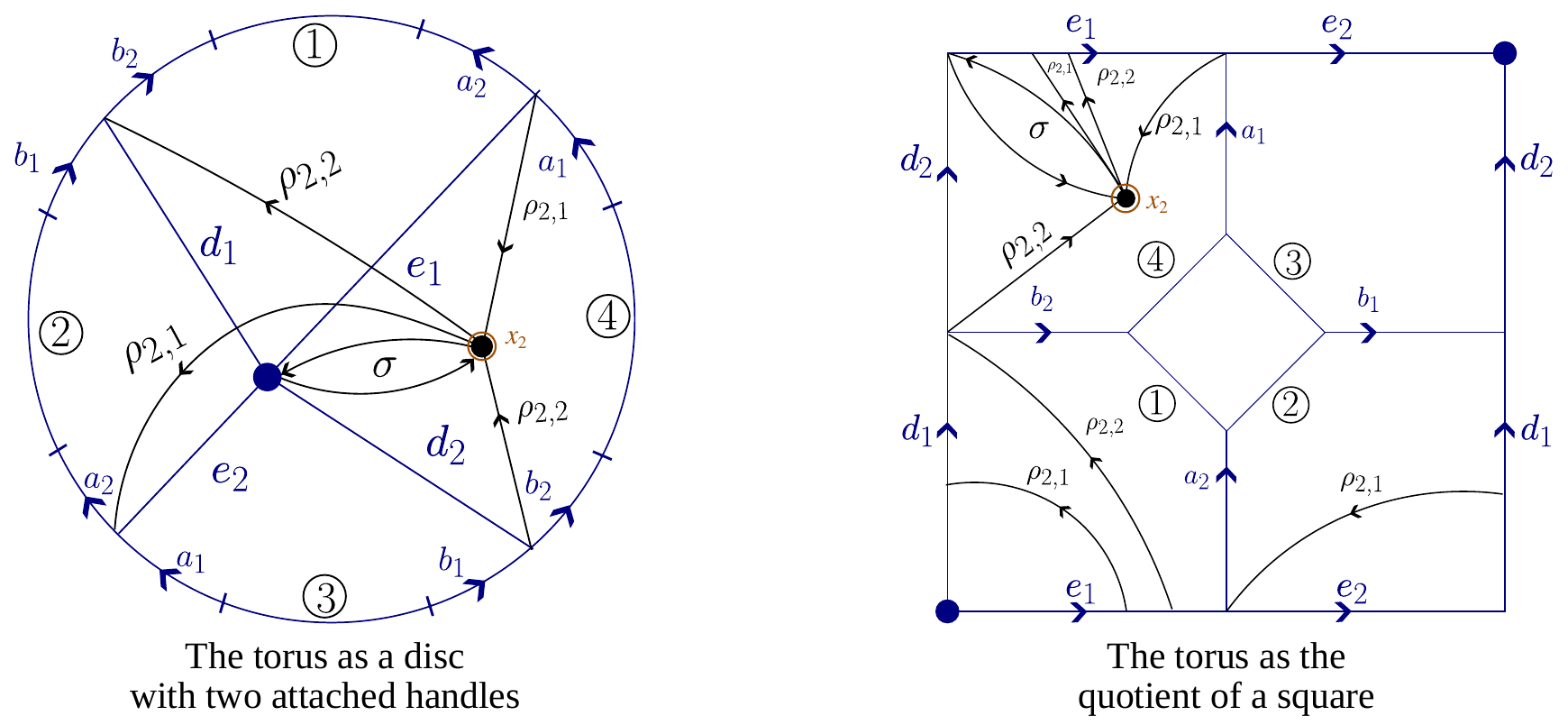}
	\label{Figure-1}
	\caption{Relation between generators}
\end{figure} 
\end{proof}

\begin{proposition} \label{presentation-B_{2}(MA_{S^{1}})-Sakuma}
	If $A$ is one of the matrices as in Proposition \ref{presentation-P_{2}(MA_{S^{1}})-Sakuma} then a presentation of $B_{2}(MA_{S^{1}})$ is 
	given by:
	
	\noindent generators: $\rho_{11}, \rho_{12}, \rho_{21}, \rho_{22}, \bar{c}, \sigma, B$
	
	\noindent relations: The relations of $P_{2}(MA_{S^{1}}),$ 
	
	\noindent $\bar{c} \sigma \bar{c}^{-1} = \sigma^{det(A)} = \sigma.$ 
\end{proposition}

We denote $x = \rho_{21}$ and $y = \rho_{22}.$ Identifying $\z [ \rho_{11} B^{-1} \rho_{21} ] \oplus \z [ \rho_{12} B^{-1} \rho_{22}  ]$ with $\mathbb{Z} \oplus \mathbb{Z} $ we have:
 
%%%%%%%%%%%%%%%%%%%%%%%%%%%%%%%%%%%%%%%%%%%%%%%%%%%%%%%%%%%%%%%%%%%%%%%%%%%%%%%%%%%%%%%%%%%%%%%%%%%%%%%%%%%%%%%%%%%%%%%%%%%%%%%%%%%%%%%   
		\begin{theorem}\cite[Theorem 12]{GonGuaLaa1}\label{remark_p2_torus}
Up to isomorphism, $P_2 ( T )$ may be written in the form $F( x , y ) \oplus \mathbb{Z} \oplus \mathbb{Z}$, and relative to this identification:
\begin{enumerate}[(a)]

	\item the homomorphism $(p_1)_\# : P_2 ( T ) \to \pi_1 ( T )$ is projection onto the group $\zsz$, in other words,
	$(p_1)_\# ( w , m , n) = ( m , n)$ for all $x\in F( x , y )$ and $m,n\in \mathbb{Z}$.
		
	\item the element $\sigma$ belongs to $B_2 ( T ) \backslash P_2 ( T)$ and satisfies $\sigma^2 = (B , 0 , 0)$, %\comj{added:} 
	where $B=[x,y^{-1}]$.
	
	\item the images of the generators of $P_2 ( T )$ under the homomorphism $l_\sigma: P_2 ( T ) \to P_2 ( T )$ given by conjugating by $\sigma$ are as follows: %\comj{$\id$ means?}
\begin{equation*}
\text{$l_\sigma( x , 0 , 0) = (B x^{-1}, 1 , 0)$, $l_\sigma( y , 0 , 0) = (B y^{-1}, 0 , 1)$,   $l_\sigma( \id , 1 , 0 ) = ( \id , 1 , 0 )$ and  $l_\sigma( \id , 0 , 1 ) = ( \id , 0 , 1 )$,}
\end{equation*}
	where $\id$ denotes the trivial element of $F(x,y)$.

		\end{enumerate}
		\end{theorem}

\begin{remark} 
In this work we use the same notations as in Theorem \ref{remark_p2_torus}.
\end{remark}

From Theorem \ref{remark_p2_torus} we have $P_{2}(T) \cong F(\rho_{21},\rho_{22}) \oplus \mathbb{Z}[\rho_{11}B^{-1}\rho_{21}] 
\oplus \mathbb{Z}[\rho_{12}B^{-1}\rho_{22}].$

		\
		
		%\noindent where $B = [x,y^{-1}]$ and $\sigma^{2} = B.$
	%	\item \textcolor{red}{ We should include here the case $A = { \left[ \begin{array}{cc} 0 & 1 \\ -1 & -1 \\ \end{array} \right]}.$}

		%\item \textcolor{red}{ We should include here the case $A = { \left[ \begin{array}{cc} 1 & 0 \\ 0 & -1 \\ \end{array} \right]}.$ }
		
		%No need to include the case 
		%$A = { \left[ \begin{array}{cc} 1 & 1 \\ 0 & -1 \\ \end{array} \right]}$ since we calculation will be performed in this case.  }
		
	%\end{enumerate}
%\end{proposition}

%\textcolor{red}{W. EU SUGIRO TROCAR TODO O ENUNCIADO DA PROPOSIÇÃO %18 ACIMA PELO ENUNCIADO QUE ESTÁ LOGO ABAIXO. FIZ AS CONTAS AGORA VOCÊS TEM QUE VERIFICAR. PRECISA TAMBÉM CHECAR OS NÚMEROS DAS PROPOSIÇÕES QUE ESTÁ SENDO CITADA, POIS COMO ESTOU INCLUINDO NOVAS PROPOSIÇÕES DAÍ OS NÚMEROS MUDOU TUDO.}

%%%%%%%%%%%%%%%%%%%%%%%%%%%%%%%%%

\begin{proposition} \label{prop-conjugations}
Let
\[
 B=[x,y^{-1}],\quad x=\rho_{21},\quad y=\rho_{22},\quad
 w=\rho_{11}B^{-1}\rho_{21},\quad z=\rho_{12}B^{-1}\rho_{22}.
\]
Then
\[
 P_2(M_A)_{S^1}\cong\big(F(x,y)\oplus F(w)\oplus F(z)\big)\rtimes F(\widetilde c),
\]
where the action of $\widetilde c$ is determined by the following relations.
\begin{enumerate}
\item[(1)] If $A=\begin{pmatrix}-1&n\\0&-1\end{pmatrix}$, $n\leq0$, then
\[
\begin{aligned}
 \widetilde cx\widetilde c^{-1}&=Bx^{-1}, &
 \widetilde cy\widetilde c^{-1}&=By^{-1}x^{-n}, &
 \widetilde cw\widetilde c^{-1}&=w^{-1},\\
 \widetilde cz\widetilde c^{-1}&=w^{-n}z^{-1}, &
 \widetilde cB\widetilde c^{-1}&=B.
\end{aligned}
\]
\item[(2)] If $A=\begin{pmatrix}0&-1\\1&0\end{pmatrix}$, then
\[
\begin{aligned}
 \widetilde cx\widetilde c^{-1}&=xy^{-1}x^{-1}, &
 \widetilde cy\widetilde c^{-1}&=x, &
 \widetilde cw\widetilde c^{-1}&=z^{-1},\\
 \widetilde cz\widetilde c^{-1}&=w, &
 \widetilde cB\widetilde c^{-1}&=B.&
\end{aligned}
\]
%\item[(3)] If $A=\begin{pmatrix}0&1\\-1&-1\end{pmatrix}$, then
%\[
%\begin{aligned}
% \widetilde cx\widetilde c^{-1}&=y, &
% \widetilde cy\widetilde c^{-1}&=x^{-1}y^{-1}, &
% \widetilde cw\widetilde c^{-1}&=z,\\
% \widetilde cz\widetilde c^{-1}&=B^{-1}(xB^{-1}x^{-1})(xyB^{-1}y^{-1}%x^{-1})w^{-1}z^{-1}, &
 %\widetilde cB\widetilde c^{-1}&=B.
%\end{aligned}
%\]
\item[(3)] If $A=\begin{pmatrix}1&0\\0&-1\end{pmatrix}$, then
\[
\begin{aligned}
 \widetilde cx\widetilde c^{-1}&=xB^{-1}, &
 \widetilde cy\widetilde c^{-1}&=By^{-1}B^{-1}, &
 \widetilde cw\widetilde c^{-1}&=w,\\
 \widetilde cz\widetilde c^{-1}&=z^{-1}, &
 \widetilde cB\widetilde c^{-1}&=B^{-1}.
\end{aligned}
\]

\item[(4)] If $A=\begin{pmatrix}1&1\\0&-1\end{pmatrix}$, then
\[
\begin{aligned}
 \widetilde cx\widetilde c^{-1}&=B^{-1}x, &
 \widetilde cy\widetilde c^{-1}&=y^{-1}x^{-1}, &
 \widetilde cw\widetilde c^{-1}&=w,\\
 \widetilde cz\widetilde c^{-1}&=w^{-1}z^{-1}, &
 \widetilde cB\widetilde c^{-1}&=B^{-1}.
\end{aligned}
\]
\end{enumerate}
Moreover, for the extension to the full braid group $B_2(M_A)_{S^1}$,
\[
 \sigma^2=B,\qquad
 \sigma x\sigma^{-1}=Bx^{-1}w,\qquad
 \sigma y\sigma^{-1}=By^{-1}z,\qquad
 \sigma w\sigma^{-1}=w,\qquad
 \sigma z\sigma^{-1}=z.
\]
Finally, $\widetilde c\sigma\widetilde c^{-1}=\sigma^{\det(A)}$. Thus
$\widetilde c\sigma\widetilde c^{-1}=\sigma$ in cases (1)--(2), whereas
$\widetilde c\sigma\widetilde c^{-1}=\sigma^{-1}$ in cases (3)--(4).
\end{proposition}

\begin{proof}
By Theorem \ref{remark_p2_torus},
\[
 P_2(T)\cong F(x,y)\oplus\mathbb Z[w]\oplus\mathbb Z[z],\qquad
 B=[x,y^{-1}],
\]
with $x=\rho_{21}$, $y=\rho_{22}$,
$w=\rho_{11}B^{-1}\rho_{21}$, and $z=\rho_{12}B^{-1}\rho_{22}$.
Moreover, $(p_1)_*:P_2(T)\to\pi_1(T)$ is the projection onto the two
abelian factors generated by $w$ and $z$. By Theorem~9,
\[
 P_2(M_A)_{S^1}\cong P_2(T)\rtimes F(\widetilde c),
\]
so it remains to determine the action of $\widetilde c$ on $x,y,w,z$.

\noindent\textbf{Case (1).}
For $A=\begin{pmatrix}-1&n\\0&-1\end{pmatrix}$, $n\leq0$, Proposition~12 gives
\[
 \widetilde c\rho_{k1}\widetilde c^{-1}=B\rho_{k1}^{-1},\qquad
 \widetilde c\rho_{k2}\widetilde c^{-1}=B\rho_{k2}^{-1}\rho_{k1}^{-n}.
\]
Taking $k=2$ yields
$\widetilde cx\widetilde c^{-1}=Bx^{-1}$ and
$\widetilde cy\widetilde c^{-1}=By^{-1}x^{-n}$.
Since $B=[x,y^{-1}]$, direct substitution gives
$\widetilde cB\widetilde c^{-1}=B$. Applying the same conjugation to the
definitions of $w$ and $z$ gives
\[
 \widetilde cw\widetilde c^{-1}=w^{-1},\qquad
 \widetilde cz\widetilde c^{-1}=w^{-n}z^{-1}.
\]
This proves (1).

\noindent\textbf{Case (2).}
For $A=\begin{pmatrix}0&-1\\1&0\end{pmatrix}$, Proposition~12 gives
\[
 \widetilde c\rho_{k1}\widetilde c^{-1}=\rho_{k1}\rho_{k2}^{-1}\rho_{k1}^{-1},\qquad
 \widetilde c\rho_{k2}\widetilde c^{-1}=\rho_{k,1}.
\]
Hence $\widetilde cx\widetilde c^{-1}=xy^{-1}x^{-1}$,
$\widetilde cy\widetilde c^{-1}=x$, and
$\widetilde cB\widetilde c^{-1}=B$. Substitution in the definitions of
$w$ and $z$ yields
\[
 \widetilde cw\widetilde c^{-1}=z^{-1},\qquad
 \widetilde cz\widetilde c^{-1}=w.
\]
This proves (2).

%\noindent\textbf{Case (3).}
%For $A=\begin{pmatrix}0&1\\-1&-1\end{pmatrix}$, Proposition~12 gives
%\[
% \widetilde c\rho_{k,1}\widetilde c^{-1}=\rho_{k,2},\qquad
% \widetilde c\rho_{k,2}\widetilde c^{-1}=\rho_{k,1}^{-1}\rho_{k,2}%^{-1}.
%\]
%Thus $\widetilde cx\widetilde c^{-1}=y$,
%$\widetilde cy\widetilde c^{-1}=x^{-1}y^{-1}$, and
%$\widetilde cw\widetilde c^{-1}=z$. Direct substitution gives
%\[
% \widetilde cz\widetilde c^{-1}
% =B^{-1}(xB^{-1}x^{-1})(xyB^{-1}y^{-1}x^{-1})w^{-1}z^{-1},\qquad
% \widetilde cB\widetilde c^{-1}=B.
%\]
%This proves (3).

\noindent\textbf{Case (3).}
For $A=\begin{pmatrix}1&0\\0&-1\end{pmatrix}$, Proposition~12 gives
\[
 \widetilde c\rho_{k1}\widetilde c^{-1}=\rho_{k1}B^{-1},\qquad
 \widetilde c\rho_{k2}\widetilde c^{-1}=B\rho_{k2}^{-1}B^{-1}.
\]
For $k=2$ this yields
$\widetilde cx\widetilde c^{-1}=xB^{-1}$ and
$\widetilde cy\widetilde c^{-1}=By^{-1}B^{-1}$. Also,
$\widetilde cB\widetilde c^{-1}=B^{-1}$, and the definitions of $w,z$ give
\[
 \widetilde cw\widetilde c^{-1}=w,\qquad
 \widetilde cz\widetilde c^{-1}=z^{-1}.
\]

\noindent\textbf{Case (4).}
For $A=\begin{pmatrix}1&1\\0&-1\end{pmatrix}$, item (5) of
Proposition~\ref{presentation-P_{2}(MA_{S^{1}})-Sakuma} gives
\[
\widetilde c\rho_{21}\widetilde c^{-1}=B^{-1}\rho_{21},\qquad
\widetilde c\rho_{22}\widetilde c^{-1}=\rho_{22}^{-1}\rho_{21}^{-1}.
\]
Thus $\widetilde cx\widetilde c^{-1}=B^{-1}x$ and
$\widetilde cy\widetilde c^{-1}=y^{-1}x^{-1}$.
Since $B=[x,y^{-1}]$, direct substitution gives
$\widetilde cB\widetilde c^{-1}=B^{-1}$. Applying the same conjugation
to the definitions of $w,z$ gives
\[
\widetilde cw\widetilde c^{-1}=w,\qquad
\widetilde cz\widetilde c^{-1}=w^{-1}z^{-1}.
\]
This completes the description of $P_2(M_A)_{S^1}$.
For the full braid group, Theorem~14 gives
\[
 \sigma^2=B,\qquad
 \sigma x\sigma^{-1}=Bx^{-1}w,\qquad
 \sigma y\sigma^{-1}=By^{-1}z,\qquad
 \sigma w\sigma^{-1}=w,\qquad
 \sigma z\sigma^{-1}=z.
\]
Finally, Proposition~13 gives
$\widetilde c\sigma\widetilde c^{-1}=\sigma^{\det(A)}$.
Since $\det(A)=1$ in cases (1)--(2) and $\det(A)=-1$ in cases (3)--(4), the
last assertions follow.
\end{proof}

%\

%\textcolor{red}{\&\&\&\&\&\&\&\&\&\&\&\&\&\&}

%\

For our purposes, it is important to note that the homomorphism $\rho_{\#}: P_{2}(MA_{S^{1}}) \rightarrow \pi_{1}(MA, $ $ <x_{1},0>)$ in 
Diagram \ref{diag_borsuk_braid} 
is given by;
$$ \rho_{\#}: \left \{\begin{array}{l}
x \mapsto \id \\
y \mapsto \id \\
B \mapsto \id \\
w \mapsto \alpha^{-1} \\
z \mapsto \beta \\
\tilde{c} \mapsto c \\
\end{array} \right.
$$

%%%%%%%%%%%%%%%%%%%%%%%%%%%%%%%%%%%%%%%%%%

%%%%%%%%%%%%%%%%%%%%%%%%%%%%%%%%%%%
%%%%%%%%%%%%%%%%%%%%%%%%%%%%%%%%%%%%%%%%%%%%%%%%%

\section{Homotopy classes of maps over $S^1$ and the main result}

\

%\textcolor{red}{W. VOU SUGERIR UM NOVO COMEÇO PARA ESSA SEÇÃO. ACHO %QUE DEVERIAMOS COMEÇAR LEMBRANDO DO DIAGRAMA DIRETO PARA FIBRADOS %QUE ESTÁ NO ARTIGO DA TOPOLOGY, POIS É ISSO QUE VAMOS USAR. VOU %SUGERI AQUI UMA ESCRITA DE COMEÇO DESTA SEÇÃO E TAMBÉM DO NOVO  %ENUNCIADO DO TEOREMA PRINCIPAL QUE TEM QUE SER MUDADO POIS TEM %INVOLUÇÕES LÁ QUE NÃO SÃO SOBRE S1 E PORTANTO TEM QUE SER RETIRADAS. %A SUGESTÃO DE ESCRITA VAI SER ATÉ O FINAL DO ENUNCIADO DO TEOREMA. A %PROVA NÃO MEXI EM NADA. A ESCRITA ANTIGA DO COMEÇO DESTA SEÇÃO ESTÁ %ABAIXO.}

%\

%%%%%%%%%%%%%%%%%%%%%%%%%%%%%%

%\textcolor{red}{\{!D!16Oct-2026 Precisa %atualizar esta frase. Temos agora $\beta_1>1$ %vou escrever a nova versao\}}  

%This section is devoted to proving our main %result. We consider fiber torus bundles over %$S^{1}$ where the first Betti number is 1. %The case where the first Betti number is %granter than 1 is in \cite[Theorem 16]%{GonLaaSil25}.
%We begin by recalling the following result %from \cite{GonLaaSil25}.

This section is devoted to prove our main result. We consider the fiber torus bundles over $S^{1}$ $\mathcal{MA}$ where the matrices $A$ are the one´s given  by  Theorem \ref{classification-involutions-2}. The other cases  of matrices $A$ are in \cite[Theorem 16]{GonLaaSil25}.
We begin by recalling the following result from \cite{GonLaaSil25}.

\begin{theorem}\label{mainborsuk_braid}
	Let $S_{M} \rightarrow M \stackrel{p}{\rightarrow} S^{1}$ and $S_{N} \rightarrow N \stackrel{q}{\rightarrow} S^{1}$	be fiber bundles whose fibers are $K(\pi,1)$ closed surfaces and $M$ is equipped with a free involution $\tau$ over $S^1$. Let $m_1 \in M$ and $n_1 \in N$ be base points such that $p(m_1) = q(n_1)$.
	%	
	%Let $(M , m_1)$ and $(N , n_1)$ be pointed fiber bundles with base $S^{1},$ projection maps $p: M \rightarrow S^{1},$ 
	%$q: N \rightarrow S^{1}$  and fiber closed surfaces $S_{M}$ and $S_{N},$ respectively, such that $\pi_i ( S_{M} , m_1 )$ and $\pi_i ( S_{N} , n_1)$ are trivial for all $i \geq 2$, and $\tau: M \to M$ a fiber-preserving free involution. 
	%
	\begin{enumerate}[(a)]
		
		\item\label{part-a} Given a pointed homotopy class $\alpha \in [M , m_1 ; N , n_1]_{S^{1}}$, the following conditions are equivalent:
		
		\begin{enumerate}[(1)]
			
			\item\label{item1} $\alpha$ does not have the Borsuk-Ulam property with respect to $\tau$, that is, there exists a map $f: (M,m_1) \to (N,n_1)$ over $S^1$ that represents $\alpha$ that satisfies $f(\tau(z)) \neq f(z)$ for all $z \in M$.
			
			\item\label{item2} there exist homomorphisms $\varphi: \pi_1 ( M , m_1) \to P_2 (N)_{S^{1}}$ and $\psi: \pi_1 (M_\tau, \pi_\tau (m_1)) \to B_2 ( N )_{S^{1}} $ for which the following diagram is commutative:
			
			\begin{equation}\label{diag_borsuk_braid}\begin{gathered}\xymatrix{
						\pi_1 (M,m_1) \ar@{.>}[rr]^{\varphi} \ar[dd]_{(\pi_\tau)_\#} \ar@/^0.9cm/[rrrr]^{ \alpha_\# } \ar[dr]^-{p_{\#}} 
						&& P_2(N)_{S^{1}} \ar[dd]^-{(\pi_{\tau^{'}})_{\#}} \ar[rr]^{(p_1)_\#} \ar[dl]_-{({q \circ p_{1}})_{\#}} && \pi_1(N,n_1)  \\
						&  \pi_{1}(S^{1},p(m_{1}))  &  & &  \\
						\pi_1(M_\tau,\pi_\tau(m_1)) \ar@{.>}[rr]^{\psi} \ar[rd]_{\theta_\tau} \ar[ur]^-{ \overline{p}_\# } && B_2(N)_{S^{1}} \ar[ld]^{\theta_{\tau^{'}}} \ar[ul]_-{\overline{q \circ p_1}_\# } && \\
						& \ztwo .& & &
			}\end{gathered}\end{equation}
			%
			%where $\overline{q}([<x,t>,<y,t>]) = <t> \, \in S^{1}$ and $\rho : F_2 ( N_{S^{1}} ) \to N$ is projection onto the first coordinate. 
			%
		\end{enumerate}

		\item \label{part-b} Let $\beta\in [M , N]_{S^{1}}$. Then there exists $\alpha  \in [ M , m_1 ; N , n_1]_{S^{1}}$  such that  $\beta =  \alpha_\free$. 
		Further $\beta$ has the Borsuk--Ulam property with respect to $\tau$ if and only if $\alpha$ has the Borsuk--Ulam property with respect to $\tau$.

	\end{enumerate}
	
\end{theorem}		

\subsection {Homotopy classes of maps  over $S^1$}
For each exceptional matrix  $A$ as above we will describe     the set of homotopy classes of maps over  $S^1$ by means of the homomorphisms $f_{\#}: \pi_{1}(MA,0) \to \pi_{1}(MA,0)$ where $f$ belongs to the homotopy class.  From \cite[Proposition 1.7]{GonPenVie04} we have;

\begin{proposition}\label{homotcla}  We have a short exact sequence $ 1 \longrightarrow \pi_{1}(\mathbb{T}^2) \longrightarrow \pi_{1}(MA) \longrightarrow \pi_{1}(S^{1}) \longrightarrow 1 $ which splits, and the action $ \mathbb{Z} \longrightarrow  Aut(\pi_{1}(\mathbb{T}^2))$ which comes from the section $s_{0}$ is given by  $c.\gamma = <s_0> \gamma <s_0>^{-1} = A_{\#}(\gamma)$, where $c = p_{\#}(<s_{0}>)$ is the generator of $\pi_{1}(S^{1}). $ Hence $\pi_{1}(MA) \cong \pi_{1}(\mathbb{T}^2) \rtimes   \mathbb{Z} $	a semidirect product.
\end{proposition}

\smallskip

Consider the loops in $MA$  given by; $\alpha(t) = <[(t,0)],0> $, $\beta(t) = $ $ <[(0,t)],0> $ and $c(t) =$ $ <[(0,0)],t> $ for $t \in [0,1]$. Given $f: MA \to MA$ a map over $S^{1},$ then $f$ induces a map $f|_{\mathbb{T}^{2}}$ by restriction of $f$ to the fiber $\mathbb{T}^{2}.$  We denote by $D$ the matrix of the induced homomorphism of  $f|_{\mathbb{T}^{2}}$ on the fundamental group of $\mathbb{T}^{2}.$ From \cite[Theorem 2.1]{GonPenVie04} we have the following theorem that provides a relationship between the matrices $A$ and $D$, where 
$$ A = { \left[ \begin{array}{cc} a_{11} & a_{12} \\ a_{21} & a_{22} \\ \end{array} \right]} \,\,\,\, and \,\,\,\, 
D = { \left[ \begin{array}{cc} b_{1} & b_{3} \\ b_{2} & b_{4} \\ \end{array} \right]}. $$

\begin{proposition} \label{GonPenVie04-theorem1}
	
	\begin{enumerate}[(1)]
		
		\item $\pi_{1}(MA,0) = \langle \alpha, \beta, c | [\alpha,\beta] = 1, c \alpha c^{-1} = \alpha^{a_{11}} \beta^{a_{21}} , 
		c \beta c^{-1}  $ $ = \alpha^{a_{12}} \beta^{a_{22}} \rangle $ 
		
		\item $D$  commutes with $A$.

		\item The induced homomorphism $f_{\#}: \pi_{1}(MA,0) \longrightarrow \pi_{1}(MA,0) $ is given by; $f_{\#}(\alpha) = \alpha^{b_{1}} \beta^{b_{2}} $, $f_{\#}(\beta) = \alpha^{b_{3}} \beta^{b_{4}} $, $f_{\#}(c) = \alpha^{c_{1}} \beta^{c_{2}} c .$
		
	\end{enumerate}
	
\end{proposition}

\begin{corollary}Let $MA$ be a fiber bundle that admits a free involution over $S^{1}.$ 
\begin{enumerate}[\bfseries (1)]
		\item Let $A = \left[\begin{array}{cc}
			-1 & n \\
			0 & -1 \\
		\end{array}\right]$ with $n < 0.$ 
        %Suppose \textcolor{red}{\{$n>0$\} $n \neq 0.$  %In this case, 
        Given a homotopy class 
        $\delta = [f] \in [MA,0; MA,0]_{S^{1}}$ then 
        %from Proposition \ref{GonPenVie04-theorem1}  
        the homomorphism $f_{\#}: \pi_{1}(MA,0) \to \pi_{1}(MA,0)$ is given by $f_{\#}(\alpha) = \alpha^{r},$ $f_{\#}(\beta) = \alpha^{s} \beta^{r}$ and $f_{\#}(c) = \alpha^{u} \beta^{v}c.$ 
\item Let $A = \left[\begin{array}{cc}
			-1 & 0 \\
			0 & -1 \\
		\end{array}\right].$ Given a homotopy class $\delta = [f] \in [MA,0; MA,0]_{S^{1}}$ 
        %then from Proposition \ref{GonPenVie04-theorem1}  
        the homomorphism $f_{\#}: \pi_{1}(MA,0) \to \pi_{1}(MA,0)$ is given by $f_{\#}(\alpha) = \alpha^{r_1} \beta^{r_2},$ $f_{\#}(\beta) = \alpha^{r_3} \beta^{r_4}$ and $f_{\#}(c) = \alpha^{u} \beta^{v}c.$ 
			\item Let $A = \left[\begin{array}{cc}
			0 & -1 \\
			1 & 0 \\
		\end{array}\right].$ Given a homotopy class $\delta = [f] \in [MA,0; MA,0]_{S^{1}}$ 
        %from Proposition \ref{GonPenVie04-theorem1}  
                the homomorphism $f_{\#}: \pi_{1}(MA,0) \to \pi_{1}(MA,0)$ is given by $f_{\#}(\alpha) = \alpha^{r} \beta^{s},$ $f_{\#}(\beta) = \alpha^{-s} \beta^{r}$ and $f_{\#}(c) = \alpha^{u} \beta^{v}c.$ 
\item Let $A = \left[\begin{array}{cc}
	1 & 0 \\
	0 & -1 \\
\end{array}\right].$ Given a homotopy class $\delta=[f]\in[MA,0;MA,0]_{S^1}$
%Proposition \ref{GonPenVie04-theorem1} implies that the %matrix of
the homomorphism
%induced by $f$ on the fiber commutes with $A$. Hence it is diagonal, and we may write
$f_{\#}: \pi_{1}(MA,0) \to \pi_{1}(MA,0)$ is given by 
$f_{\#}(\alpha)=\alpha^r$, $f_{\#}(\beta)=\beta^t$, and $f_{\#}(c)=\alpha^u\beta^v c$.
%There are exactly three over $S^{1}$ free involutions %on $MA$, denoted by $\tau_{15}$, $\tau_{16}$, and $%\tau_{17}$. We have
%$MA_{\tau_{15}}\simeq MA$, $MA_{\tau_{16}}\simeq MA$, and $MA_{\tau_{17}}\simeq MB$, where
%$B=\left[\begin{array}{cc}1&1\\0&-1\end{array}\right]$.
%\begin{enumerate}
%	\item[\bfseries (4.1)] $\delta$ ????? with respect to $\tau_{15}$. ????
%	\item[\bfseries (4.2)] $\delta$ ??????? with respect to $\tau_{16}$. ????
%	\item[\bfseries (4.3)] $\delta$ ??????  with respect to $\tau_{17}$. ????

\item Let $A=\left[\begin{array}{cc}
1 & 1 \\
0 & -1
\end{array}\right].$ Given a homotopy class
$\delta=[f]\in[MA,0;MA,0]_{S^1}$, the homomorphism
$f_{\#}:\pi_1(MA,0)\to\pi_1(MA,0)$ is given by
$f_{\#}(\alpha)=\alpha^r$, $f_{\#}(\beta)=\alpha^s\beta^{r-2s}$,
and $f_{\#}(c)=\alpha^u\beta^v c$.
\end{enumerate}
\end{corollary}
\begin{proof} From Proposition \ref{homotcla} it suffices to look the matrices which commute with $A$. This follows by straightforward calculation. %\cite{Sak} result ???
\end{proof}

%\textcolor{red}{\{Desnecessário este %paragrafo que segue. Ja dizemos que matrizes %A vamos consider Remark 9. Tambem porque    %Alem disto o que esta escrito nao reproduz %corretamente o que se quer. Tambem acho que %devve ser `an exceptional`ao inves de a %exceptional. Basta dizer: Now we state our %main result.   \}} Given $MA^{'}$ a torus %bundle over $S^{1}$ where $A^{'}$ is a %exceptional monodromy matrix of $MA^{'}$ and %$\beta_{1}(MA^{'}) = 1,$ the first Betti %number of $MA^{'},$ then by \cite{Sak}, %$(A^{'})^{\pm 1}$ is conjugate to one of the %matrices $ A$ given in the Theorem \ref{main-%theorem-22}.

\subsection{The main result}  
%%%%%%%%%%%%%%%%%%%%%%%%%%%%%%%%%%%%%%%%%%%%%%%%%%%%%%%%%%%%%%
%%%%%%%%%%%%%%%%%%%%%%%%
Now we state and proof the main result. 
\begin{theorem}[{\bf Main result}] \label{main-theorem-22} 
	
Let $MA$ be a fiber bundle that admits a free involution over $S^{1}.$

	\begin{enumerate}[\bfseries (1)]
		
		\item Let $A = \left[\begin{array}{cc}
			-1 & n \\
			0 & -1 \\
		\end{array}\right]$ with $n  < 0.$ 
 %       \textcolor{red}{\{!D!16Oct-2026 Aqui deve ser dito $n<0$ pois n=0 \'e o item 2\}}
   Given a homotopy class $\delta = [f] \in [MA,0; MA,0]_{S^{1}}$ we have that
                %then from Proposition \ref{GonPenVie04-%theorem1} 
               the homomorphism 
                $f_{\#}: \pi_{1}(MA,0) \to \pi_{1}(MA,0)$ is given by $f_{\#}(\alpha) = \alpha^{r},$ $f_{\#}(\beta) = \alpha^{s} \beta^{r}$ and $f_{\#}(c) = \alpha^{u} \beta^{v}c.$ 
		% \textcolor{black}{N\~ao seria 
		%$f_{\#}(\alpha) = \alpha,$ $f_{\#}(\beta) = \alpha^{s} \beta^{r}$ and $f_{\#}(c) = \alpha^{u} \beta^{v}c.$ 

		\begin{enumerate}
			
			\item[\bfseries (1.1)] If $n$ is odd, then $MA$ has just one free involution, $\tau_{10},$ where $MA_{\tau_{10}} \simeq MB_{10},$ with 
			$B_{10} = \left[\begin{array}{cc}
				-1 & 2n \\
				0 & -1 \\
			\end{array}\right].$ 
			
			\
			
			\begin{enumerate}
				\item[\bfseries (1.1.1)] $\delta$ has the Borsuk--Ulam property with respect to $\tau_{10}$ if and only if $r$ is even. 
				
			\end{enumerate}

			\
			
			\item[\bfseries (1.2)] If $n$ is even, then there are exactly two free involutions over $S^{1}$, denoted by $\tau_{11}$ and $\tau_{12}$. We have $MA_{\tau_i}\simeq MB_i$, for $i=11,12$, where
			$B_{11} = \left[\begin{array}{cc}
				-1 & 2n \\
				0 & -1 \\
			\end{array}\right]$
			and
			$B_{12} = \left[\begin{array}{cc}
				-1 & n/2 \\
				0 & -1 \\
			\end{array}\right].$
			
			\ 
			
			\begin{enumerate}
				
				\item[\bfseries (1.2.1)] $\delta$ has the Borsuk--Ulam property with respect to $\tau_{11}$ if and only if $r$ is even. 
				
				\
				
				\item[\bfseries (1.2.2)] $\delta$ has the Borsuk--Ulam property with respect to $\tau_{12}$ if and only if $r$ and $s$ are both even.

			\end{enumerate}

		\end{enumerate}

		\item Let $A = \left[\begin{array}{cc}
			-1 & 0 \\
			0 & -1 \\
		\end{array}\right].$ Given a homotopy class $\delta = [f] \in [MA,0; MA,0]_{S^{1}}$ 
        %then from Proposition \ref{GonPenVie04-theorem1} 
        we have that the homomorphism $f_{\#}: \pi_{1}(MA,0) \to \pi_{1}(MA,0)$ is given by $f_{\#}(\alpha) = \alpha^{r_1} \beta^{r_2},$ $f_{\#}(\beta) = \alpha^{r_3} \beta^{r_4}$ and $f_{\#}(c) = \alpha^{u} \beta^{v}c.$ 
		There is exactly one free involution over $S^{1}$, denoted by $\tau_{13}$. We have $MA_{\tau_{13}} \simeq MB_{13},$ where
		$B_{13} = \left[\begin{array}{cc}
			-1 & 0 \\
			0 & -1 \\
		\end{array}\right].$

		\begin{enumerate}
			
			\item[\bfseries (2.1)]  $\delta$ has the Borsuk--Ulam property with respect to $\tau_{13}$ if and only if $r_1$ and $r_2$ are both even.

		\end{enumerate}

		\item Let $A = \left[\begin{array}{cc}
			0 & -1 \\
			1 & 0 \\
		\end{array}\right].$ Given a homotopy class $\delta = [f] \in [MA,0; MA,0]_{S^{1}}$ 
        %then from Proposition \ref{GonPenVie04-theorem1} 
        we have that the homomorphism $f_{\#}: \pi_{1}(MA,0) \to \pi_{1}(MA,0)$ is given by $f_{\#}(\alpha) = \alpha^{r} \beta^{s},$ $f_{\#}(\beta) = \alpha^{-s} \beta^{r}$ and $f_{\#}(c) = \alpha^{u} \beta^{v}c.$ 
	There is exactly one free involution over $S^{1}$ on $MA$, denoted by $\tau_{14}$. We have $MA_{\tau_{14}} \simeq MA.$

	\begin{enumerate}
		
		\item[\bfseries (3.1)] $\delta$ has the Borsuk--Ulam property with respect to $\tau_{14}$ if and only if $r+s$ is even.

	\end{enumerate}
	
\item Let $A = \left[\begin{array}{cc}
	1 & 0 \\
	0 & -1 \\
\end{array}\right].$ Given a homotopy class $\delta=[f]\in[MA,0;MA,0]_{S^1}$ we have that 
%Proposition \ref{GonPenVie04-theorem1} implies that the matrix of 
the homomorphism $f_{\#}: \pi_{1}(MA,0) \to \pi_{1}(MA,0)$ 
%induced by $f$ 
%on the fiber commutes with $A$. Hence it is diagonal, and we may write
is given by  
$f_{\#}(\alpha)=\alpha^r$, $f_{\#}(\beta)=\beta^t$, and $f_{\#}(c)=\alpha^u\beta^v c$.
There are exactly three involutions  over $S^{1}$ free involutions on $MA$, denoted by $\tau_{15}$, $\tau_{16}$, and $\tau_{17}$. We have
$MA_{\tau_{15}}\simeq MA$, $MA_{\tau_{16}}\simeq MA$, and $MA_{\tau_{17}}\simeq MB$, where
$B=\left[\begin{array}{cc}1&1\\0&-1\end{array}\right]$.

\begin{enumerate}
	\item[\bfseries (4.1)]  $\delta$ has the Borsuk-Ulam property  with respect to 
    $\tau_{15}$  if and only if $r$ is even.
    
    	\item[\bfseries (4.2)] $\delta$ does not have the Borsuk--Ulam property with respect to $\tau_{16}$.
	\item[\bfseries (4.3)] $\delta$   does not have the Borsuk-Ulam property with respect to  $\tau_{17}$.
\end{enumerate}

\item Let $A=\left[\begin{array}{cc}
1 & 1 \\
0 & -1
\end{array}\right].$ Given a homotopy class
$\delta=[f]\in[MA,0;MA,0]_{S^1}$ we have that the homomorphism
$f_{\#}:\pi_1(MA,0)\to\pi_1(MA,0)$ is given by
$f_{\#}(\alpha)=\alpha^r$, $f_{\#}(\beta)=\alpha^s\beta^{r-2s}$,
and $f_{\#}(c)=\alpha^u\beta^v c$.
There is exactly one free involution over $S^1$ on $MA$, denoted by
$\tau_{18}$. We have $MA_{\tau_{18}}\simeq MB_{18}$, where
$B_{18}=\left[\begin{array}{cc}1&0\\0&-1\end{array}\right]$.
\begin{enumerate}
\item[\bfseries (5.1)] $\delta$ has the Borsuk--Ulam property with respect
to $\tau_{18}$ if and only if $r$ is even.
\end{enumerate}
\end{enumerate}

\end{theorem}

%%%%%%%%%%%%%%%%%%%%%%%%%%%%%%%

%\textcolor{red}{\&\&\&\&\&\&\&\&\&\&\&\&\&\&}
%\textcolor{red}{\&\&\&\&\&\&\&\&\&\&\&\&\&\&}

%		\label{main-theorem-22} 
		
%%%%%%%%%%%%%%%%%%%%%%%%%%%%%%%%%%%%%%%%%%%
%%%%%%%%%%%%%%%%%%%%%%%%%%%%%%%%%%%%%%%%%%%%%
\begin{proof}(Theorem \ref{main-theorem-22}). 
Items {\bf (1.1.1)} and {\bf (1.2.1)}. From Section \ref{section-presentations} we can write;
$$ \pi_{1}(MA,<x_{1},0>) = <\alpha, \beta,c| \alpha \beta \alpha^{-1} \beta^{-1} = 1, c\alpha c^{-1} = \alpha^{-1}, 
c \beta c^{-1} = \alpha^{n}\beta^{-1}>, $$
$$\pi_{1}(MA_{\tau_{10}}, \overline{<x_{1},0>}) = <a, b , \hat{c}| a b a^{-1} b^{-1} = 1, \hat{c} a \hat{c}^{-1} = a^{-1}, 
\hat{c} b \hat{c}^{-1} = a^{2n} b^{-1}>. $$

We can consider the epimorphisms:
$$ \theta_{\tau_{10}}: \left \{ \begin{array}{l}
	a \mapsto \bar{1} \\
	b \mapsto \bar{0} \\
	\hat{c} \mapsto \bar{0} \\
\end{array} \right.
$$
and $\kappa : \pi_{1}(MA, <x_{1},0>) \rightarrow \pi_{1}(MA_{\tau_{10}}, \overline{<x_{1},0>})$ 
$$ \kappa: \left \{\begin{array}{l}
	\alpha \mapsto a^{2} \\
	\beta \mapsto b \\
	c \mapsto \hat{c} \\
\end{array} \right.
$$
to study the Diagram \ref{diag_borsuk_braid}. By presentations of $\pi_{1}(MA_{\tau_{10}}, \overline{<x_{1},0>}),$ $P_{2}(MA_{S^{1}})$ and $B_{2}(MA_{S^{1}}),$ there exists a homomorphism 
$\psi$ in the Diagram \ref{diag_borsuk_braid}, which makes it commutative, if and only if there are elements 
$Z_{1}, Z_{2},Z_{3} \in B_{2}(MA_{S^{1}}) $ such that 
\begin{equation}  \label{eq-r10} \left \{\begin{array}{l}
\psi(a) = Z_{1}, \\
\psi(b) = Z_{2}, \\
\psi(\hat{c}) = Z_{3},  \\
\psi(aba^{-1}b^{-1}) = 1, \\
\psi(\hat{c}a \hat{c}^{-1}) = \psi(a^{-1}) , \\
\psi(\hat{c} b \hat{c}^{-1}) = \psi(a^{2n}b^{-1}). \\ 
	\end{array} \right.
\end{equation}

Write \(Z_1=P_1\sigma\), \(Z_2=P_2\), and \(Z_3=P_3\bar c\), where
\(P_1,P_2,P_3\in P_2(T)\). Since \(\bar c\sigma\bar c^{-1}=\sigma\),
the relations in \eqref{eq-r10} are equivalent to
\begin{equation}
\left\{
\begin{aligned}
P_2P_1&=P_1(\sigma P_2\sigma^{-1}),\\
P_3(\bar c P_1\bar c^{-1})&=B^{-1}(\sigma P_1^{-1}P_3\sigma^{-1}),\\
P_3(\bar c P_2\bar c^{-1})P_3^{-1}P_2
   &=(P_1\sigma P_1\sigma^{-1}B)^n.
\end{aligned}
\right.
\label{eq:tau10-braids}
\end{equation}
Since \(\kappa(\alpha)=a^2\), \(\kappa(\beta)=b\), and \(\kappa(c)=\hat c\),
the compatibility conditions are
\begin{equation}
\left\{
\begin{aligned}
(p_1)_\#(P_1\sigma P_1\sigma^{-1}B)&=\alpha^r,\\
(p_1)_\#(P_2)&=\alpha^s\beta^r,\\
(p_1)_\#(P_3)&=\alpha^u\beta^v.
\end{aligned}
\right.
\label{eq:tau10-compatibility}
\end{equation}

Write \(P_i=(x^{a_i}y^{b_i}A_i;m_i,n_i)\) as in Lemma \ref{lemma-gamma}.
From \eqref{eq:tau10-compatibility} and the projection of the first equation of
\eqref{eq:tau10-braids} onto \(\mathbb Z\oplus\mathbb Z\), we obtain
\begin{equation}
\begin{gathered}
a_1=-r-2m_1,\qquad b_1=-2n_1,\qquad (a_2,b_2)=(0,0),\\
(m_2,n_2)=(-s,r),\qquad (m_3,n_3)=(-u,v).
\end{gathered}
\label{eq:tau10-exponents}
\end{equation}

If \(r\) is even, then \(a_1,b_1\) are even. Conjugating each \(Z_i\) by
\(x^{-a_1/2}y^{-b_1/2}\), we may assume \(a_1=b_1=0\).
Indeed, conjugating \(P_1\sigma\) by a word in \(F(x,y)\) adds twice its
exponent sums to those of the free part of \(P_1\) and preserves
\eqref{eq:tau10-compatibility}, since \(F(x,y)\subseteq\ker (p_1)_\#\).
Abelianizing the free parts of the second equation of
\eqref{eq:tau10-braids} now gives \(a_3=b_3=0\).
Both \(\bar c\) and \(\sigma\) fix \(B\) by conjugation. Applying $\mathcal{E}$ to
the free part of the same equation, we obtain
\begin{equation}
\mathcal{E}(A_3)+\mathcal{E}(A_1)=-1-\mathcal{E}(A_1)+\mathcal{E}(A_3),
\label{eq:tau10-obstruction}
\end{equation}
a contradiction.
If \(r\) is odd, take
\[
P_1=\left(x^{-1};\frac{1-r}{2},0\right),\qquad
P_2=(1;-s,r),\qquad P_3=(x^{-1};-u,v).
\]
The first equation of \eqref{eq:tau10-braids} holds because \(P_2=w^{-s}z^r\)
is central in \(P_2(T)\) and is fixed by \(\sigma\).
By Proposition \ref{prop-conjugations}, the second equation holds, with both sides equal to
\(B^{-1}w^{(r-1)/2-u}z^v\). Moreover,
\[
P_1\sigma P_1\sigma^{-1}B=w^{-r},
\qquad
P_3(\bar c P_2\bar c^{-1})P_3^{-1}P_2=w^{-nr}.
\]
Thus the third equation holds, and \eqref{eq:tau10-compatibility} follows
by applying \((p_1)_\#\).

By Theorem \ref{mainborsuk_braid}, \(\delta\) has the Borsuk--Ulam property with respect to
\(\tau_{10}\) if and only if \(r\) is even. The proof for \(\tau_{11}\)
is analogous.

\

Item {\bf (1.2.2)} From Section \ref{section-presentations} we can write;
$$ \pi_{1}(MA,<x_{1},0>) = <\alpha, \beta,c| \alpha \beta \alpha^{-1} \beta^{-1} = 1, c\alpha c^{-1} = \alpha^{-1}, 
c \beta c^{-1} = \alpha^{n}\beta^{-1}>, $$
$$\pi_{1}(MA_{\tau_{12}}, \overline{<x_{1},0>}) = <a, b , \hat{c}| a b a^{-1} b^{-1} = 1, \hat{c} a \hat{c}^{-1} = a^{-1}, 
\hat{c} b \hat{c}^{-1} = a^{\frac{n}{2}} b^{-1}>. $$

We can consider the epimorphisms:
$$ \theta_{\tau_{12}}: \left \{ \begin{array}{l}
	a \mapsto \bar{0} \\
	b \mapsto \bar{1} \\
	\hat{c} \mapsto \bar{0} \\
\end{array} \right.
$$
and $\kappa : \pi_{1}(MA, <x_{1},0>) \rightarrow \pi_{1}(MA_{\tau_{12}}, \overline{<x_{1},0>})$ 
$$ \kappa: \left \{\begin{array}{l}
	\alpha \mapsto a \\
	\beta \mapsto b^{2} \\
	c \mapsto \hat{c} \\
\end{array} \right.
$$
to study the Diagram \ref{diag_borsuk_braid}. By presentations of $\pi_{1}(MA_{\tau_{12}}, \overline{<x_{1},0>}),$ $P_{2}(MA_{S^{1}})$ and $B_{2}(MA_{S^{1}}),$ there exists a homomorphism 
$\psi$ in the Diagram \ref{diag_borsuk_braid}, which makes it commutative, if and only if there are elements 
$Z_{1}, Z_{2},Z_{3} \in B_{2}(MA_{S^{1}}) $ such that 
\begin{equation} \left \{\begin{array}{l}
		\psi(a) = Z_{1}, \\
		\psi(b) = Z_{2}, \\
		\psi(\hat{c}) = Z_{3},  \\
		\psi(aba^{-1}b^{-1}) = 1, \\
		\psi(\hat{c}a \hat{c}^{-1}) = \psi(a^{-1}) , \\
		\psi(\hat{c} b \hat{c}^{-1}) = \psi(a^{\frac{n}{2}}b^{-1}). \\ 
	\end{array} \right.
\end{equation}
with \(Z_1=P_1\), \(Z_2=P_2\sigma\), and \(Z_3=P_3\bar c\), where \(P_1,P_2,P_3\in P_2(T)\).
Using \(\bar c\sigma\bar c^{-1}=\sigma\), the relations in (7) are equivalent to
\begin{equation}
\left\{
\begin{aligned}
P_1P_2&=P_2\sigma P_1\sigma^{-1},\\
P_3\bar c P_1\bar c^{-1}&=P_1^{-1}P_3,\\
P_3(\bar c P_2\bar c^{-1})(\sigma P_3^{-1}P_2\sigma^{-1})B&=P_1^{n/2}.
\end{aligned}
\right.
\label{eq:tau12-braids}
\end{equation}
Since \(\kappa(\alpha)=a\), \(\kappa(\beta)=b^2\), and \(\kappa(c)=\hat c\),
the compatibility conditions are
\begin{equation}
\left\{
\begin{aligned}
(p_1)_\#(P_1)&=\alpha^r,\\
(p_1)_\#(P_2\sigma P_2\sigma^{-1}B)&=\alpha^s\beta^r,\\
(p_1)_\#(P_3)&=\alpha^u\beta^v.
\end{aligned}
\right.
\label{eq:tau12-compatibility}
\end{equation}

Write \(P_i=(x^{a_i}y^{b_i}A_i;m_i,n_i)\) as in Lemma~24.
Projecting \eqref{eq:tau12-compatibility} and the first and third equations of
\eqref{eq:tau12-braids} onto \(\mathbb Z\oplus\mathbb Z\), we obtain
\begin{equation}
\begin{gathered}
(a_1,b_1)=(0,0),\qquad (m_1,n_1)=(-r,0),\qquad (m_3,n_3)=(-u,v),\\
a_2+2m_2=-s,\qquad b_2+2n_2=r,\qquad
(a_3,b_3)=\bigl(a_2+\tfrac n2 b_2,b_2\bigr).
\end{gathered}
\label{eq:tau12-exponents}
\end{equation}

Suppose that \(r\) and \(s\) are even. Then \(a_2,b_2\) are even.
Conjugating each \(Z_i\) by \(x^{-a_2/2}y^{-b_2/2}\), we may assume that
\(a_2=b_2=0\). Indeed, conjugation of \(P_2\sigma\) by a word in \(F(x,y)\)
adds twice the exponent sums of that word to those of the free part of \(P_2\).
This conjugation preserves \eqref{eq:tau12-compatibility}, since
\((p_1)_\#\) kills \(F(x,y)\). By \eqref{eq:tau12-exponents},
\(a_3=b_3=0\) as well. Since both conjugations fix \(B\), applying $\mathcal{E}$ to
the free parts of the last two
equations of \eqref{eq:tau12-braids}, we obtain
\begin{equation}
\mathcal{E}(A_1)=-\mathcal{E}(A_1),\qquad 2\mathcal{E}(A_2)+1=\tfrac n2 \mathcal{E}(A_1),
\label{eq:tau12-obstruction}
\end{equation}
a contradiction.

Suppose now that \(r\) or \(s\) is odd. Choose
\(\varepsilon_1,\varepsilon_2\in\{0,1\}\) with
\(\varepsilon_1\equiv s\pmod 2\) and \(\varepsilon_2\equiv r\pmod 2\), and take
\[
\begin{aligned}
P_1&=(1;-r,0),\\
P_2&=\left(y^{-\varepsilon_2}x^{-\varepsilon_1};
             \frac{\varepsilon_1-s}{2},\frac{r+\varepsilon_2}{2}\right),\\
P_3&=\left(y^{-\varepsilon_2}x^{-\varepsilon_1-\frac n2\varepsilon_2};-u,v\right).
\end{aligned}
\]
The first two equations of \eqref{eq:tau12-braids} hold because
\(P_1=w^{-r}\) is central in \(P_2(T)\), is fixed by \(\sigma\), and is
inverted by \(\bar c\). The central part of the third equation and
\eqref{eq:tau12-compatibility} follow from \eqref{eq:tau12-exponents}.
Let \(Q_2,Q_3\) be the free parts of \(P_2,P_3\). The free part of the
third equation is
\[
Q_3(\bar c Q_2\bar c^{-1})
   =B^{-1}\eta(\sigma Q_2^{-1}Q_3\sigma^{-1}),
\]
where \(\eta\) is the projection onto \(F(x,y)\).
If \(\varepsilon_2=0\), then \(Q_2=Q_3=x^{-1}\), and both sides are \(B^{-1}\).
If \(\varepsilon_2=1\), then \(Q_2^{-1}Q_3=x^{-n/2}\), so the right-hand
side is \(B^{-1}(Bx^{-1})^{-n/2}\). The left-hand side is
\[
y^{-1}x^{n/2-\varepsilon_1}yB^{-1}(Bx^{-1})^{-\varepsilon_1}
   =B^{-1}(Bx^{-1})^{-n/2},
\]
using \(x^j yB^{-1}=yB^{-1}(Bx^{-1})^{-j}\). Thus
\eqref{eq:tau12-braids} and \eqref{eq:tau12-compatibility} have a common solution.

By Theorem \ref{mainborsuk_braid} \(\delta\) has the Borsuk--Ulam property with respect to
\(\tau_{12}\) if and only if \(r\) and \(s\) are both even.

\

Item {\bf (2.1)} From Section \ref{section-presentations} we can write;
$$ \pi_{1}(MA,<x_{1},0>) = <\alpha, \beta,c| \alpha \beta \alpha^{-1} \beta^{-1} = 1, c\alpha c^{-1} = \alpha^{-1}, 
c \beta c^{-1} = \beta^{-1}>, $$
$$\pi_{1}(MA_{\tau_{13}}, \overline{<x_{1},0>}) = <a, b , \hat{c}| a b a^{-1} b^{-1} = 1, \hat{c} a \hat{c}^{-1} = a^{-1}, 
\hat{c} b \hat{c}^{-1} =  b^{-1}>. $$

We can consider the epimorphisms:
$$ \theta_{\tau_{13}}: \left \{ \begin{array}{l}
	a \mapsto \bar{1} \\
	b \mapsto \bar{0} \\
	\hat{c} \mapsto \bar{0} \\
\end{array} \right.
$$
and $\kappa : \pi_{1}(MA, <x_{1},0>) \rightarrow \pi_{1}(MA_{\tau_{13}}, \overline{<x_{1},0>})$ 
$$ \kappa: \left \{\begin{array}{l}
	\alpha \mapsto a^{2} \\
	\beta \mapsto b \\
	c \mapsto \hat{c} \\
\end{array} \right.
$$
to study the Diagram \ref{diag_borsuk_braid}. By presentations of $\pi_{1}(MA_{\tau_{13}}, \overline{<x_{1},0>}),$ $P_{2}(MA_{S^{1}})$ and $B_{2}(MA_{S^{1}}),$ there exists a homomorphism 
$\psi$ in the Diagram \ref{diag_borsuk_braid}, which makes it commutative, if and only if there are elements 
$Z_{1}, Z_{2},Z_{3} \in B_{2}(MA_{S^{1}}) $ such that 
\begin{equation} \left \{\begin{array}{l}
		\psi(a) = Z_{1}, \\
		\psi(b) = Z_{2}, \\
		\psi(\hat{c}) = Z_{3},  \\
		\psi(aba^{-1}b^{-1}) = 1, \\
		\psi(\hat{c}a \hat{c}^{-1}) = \psi(a^{-1}) , \\
		\psi(\hat{c} b \hat{c}^{-1}) = \psi(b^{-1}). \\ 
	\end{array} \right.
\end{equation}
where $Z_{1} = P_{1}\sigma,$ $Z_{2} = P_{2},$  $Z_{3} = P_{3}\bar{c},$ and $P_{1},P_{2},P_{3} \in P_{2}(T),$ that is, there exists a homomorphism $\psi$ in the Diagram \ref{diag_borsuk_braid}, which makes it commutative,
if and only if there are elements 
$P_{1},P_{2},P_{3} \in P_{2}(T)$ such that
\begin{equation} \label{systemII3-2.1} \left \{\begin{array}{l}
		P_{2}P_{1} =  P_{1} \sigma P_{2} \sigma^{-1}, \\
		P_{3} (\bar{c} P_{1} \bar{c}^{-1}) (\sigma P_3^{-1} \sigma^{-1}) = B^{-1} (\sigma P_{1}^{-1} \sigma^{-1}), \\
		P_{3} (\bar{c} P_{2} \bar{c}^{-1}) P_3^{-1} = P_{2}^{-1}. \\ 
	\end{array} \right.
\end{equation}

Given a homotopy class $\delta = [f] \in [MA; MA]_{S^{1}}$  we have $f_{\#}(\alpha) = \alpha^{r_1} \beta^{r_2},$ 
$f_{\#}(\beta) = \alpha^{r_3} \beta^{r_4}$ and $f_{\#}(c) = \alpha^{u} \beta^{v}c.$ Suppose that there exists a solution in the System 
\eqref{systemII3-2.1}. In this case we must have;
\begin{equation} \label{equationII3-2.1} 
	\left \{\begin{array}{l}
		p_{1\#}( P_{1} \sigma P_1 \sigma^{-1}) = \alpha^{r_1} \beta^{r_2}, \\
		p_{1\#}( P_{2}) = \alpha^{r_3} \beta^{r_4}, \\
		p_{1\#}( P_{3}) = \alpha^{u} \beta^{v}. \\ 
	\end{array} \right.
\end{equation}

Using the expressions for $P_1,P_2$ and $P_3$ given in Lemma \ref{lemma-gamma} and projecting the equations of System \eqref{systemII3-2.1} in the subgroup $\mathbb{Z} \oplus \mathbb{Z}$ of $P_{2}(T)$ we obtain;

\begin{equation} \label{equationII3-2.1-2} \left \{\begin{array}{l}
		P_{1} = (x^{a_1} y^{b_1}A_{1}; m_1, n_1), \\
		P_{2} = (x^{a_2} y^{b_2} A_{2}; -r_3, r_4), \\ 
		P_{3} = (x^{a_1} y^{b_1} A_{3}; -u, v). \\
	\end{array} \right.
\end{equation}
where $2m_1+a_1 = -r_1$ and $2n_1+b_1 = r_2.$ Therefore, given $r_1$ and $r_2$ we can choose $m_1$ and $n_1$ such that $a_1,b_1 \in \{0,-1\}.$ 
Projecting the second equation of the System \eqref{systemII3-2.1} in the free part, $F(x,y),$ of $P_2(T)$ we obtain:
\begin{equation} \label{equationII3-2.1-3}
	\begin{array}{l}
		x^{a_1}y^{b_1} A_3 (Bx^{-1})^{a_1} (By^{-1})^{b_1} (\bar{c} A_1 \bar{c}^{-1})(\sigma A_3^{-1} \sigma^{-1})(By^{-1})^{-b_1} (Bx^{-1})^{-a_1}   =  \\
		 B^{-1} (\sigma A_1^{-1} \sigma^{-1})(By^{-1})^{-b_1} (Bx^{-1})^{-a_1}.
	\end{array}
\end{equation}

Applying the homomorphism $\mathcal{E}$ in Equation 
\eqref{equationII3-2.1-3} we obtain $0 = 1+ a_1b_1 + a_1 + b_1 + 2\bar{k},$ for some integer $\bar{k}.$ Therefore, if $a_1 = b_1 = 0,$ which is equivalent $r_1$ and $r_2$ both even, the System \eqref{systemII3-2.1} can not have a solution. 

If $a_1 = 0$ and $b_1 = -1$ or $a_1 = -1$ and $b_1 = 0$ then $P_1 =  (x^{a_1} y^{b_1}; m_1, n_1),$ $P_{2} = (\id; -r_3, r_4)$ and $P_{3} = (x^{a_1} y^{b_1} ; -u, v)$ is a solution for the System \eqref{systemII3-2.1}. If  $a_1 = -1$ and $b_1 = -1$ then $P_1  = (x^{a_1+2} y^{b_1} B^{-1}; m_1-1, n_1),$ $P_{2} = (\id; -r_3, r_4)$ and $P_{3} = (x^{a_1+2} y^{b_1} B^{-1}; -u, v)$ is a solution for the System.

%\

%Item {\bf (2.2)}  This case is analogous to %the case 1.2.4 of Theorem \ref{main-theorem-1}.

\

Item {\bf (3.1)} From Section \ref{section-presentations} we can write;
$$ \pi_{1}(MA,<x_{1},0>) = <\alpha, \beta,c| \alpha \beta \alpha^{-1} \beta^{-1} = 1, c\alpha c^{-1} = \beta, 
c \beta c^{-1} = \alpha^{-1}>, $$
$$\pi_{1}(MA_{\tau_{14}}, \overline{<x_{1},0>}) = <a, b , \hat{c}| a b a^{-1} b^{-1} = 1, \hat{c} a \hat{c}^{-1} = b, 
\hat{c} b \hat{c}^{-1} =  a^{-1}>. $$

We can consider the epimorphisms:
$$ \theta_{\tau_{14}}: \left \{ \begin{array}{l}
	a \mapsto \bar{1} \\
	b \mapsto \bar{1} \\
	\hat{c} \mapsto \bar{0} \\
\end{array} \right.
$$
and $\kappa : \pi_{1}(MA, <x_{1},0>) \rightarrow \pi_{1}(MA_{\tau_{14}}, \overline{<x_{1},0>})$ 
$$ \kappa: \left \{\begin{array}{l}
	\alpha \mapsto ab \\
	\beta \mapsto a^{-1}b \\
	c \mapsto \hat{c} \\
\end{array} \right.
$$
to study the Diagram \ref{diag_borsuk_braid}. By presentations of $\pi_{1}(MA_{\tau_{14}}, \overline{<x_{1},0>}),$ $P_{2}(MA_{S^{1}})$ and $B_{2}(MA_{S^{1}}),$ there exists a homomorphism 
$\psi$ in the Diagram \ref{diag_borsuk_braid}, which makes it commutative, if and only if there are elements 
$Z_{1}, Z_{2},Z_{3} \in B_{2}(MA_{S^{1}}) $ such that 
\begin{equation} \left \{\begin{array}{l}
		\psi(a) = Z_{1}, \\
		\psi(b) = Z_{2}, \\
		\psi(\hat{c}) = Z_{3},  \\
		\psi(aba^{-1}b^{-1}) = 1, \\
		\psi(\hat{c}a \hat{c}^{-1}) = \psi(b) , \\
		\psi(\hat{c} b \hat{c}^{-1}) = \psi(a^{-1}). \\ 
	\end{array} \right.
\end{equation}

\begin{equation}
\begin{aligned}
[Z_1,Z_2]&=1, & Z_3Z_1Z_3^{-1}&=Z_2, & Z_3Z_2Z_3^{-1}&=Z_1^{-1}.
\end{aligned}
\label{eq:tau14-psi}
\end{equation}
Write \(Z_1=P_1\sigma\), \(Z_2=P_2\sigma\), and \(Z_3=P_3\bar c\), where
\(P_1,P_2,P_3\in P_2(T)\). Since \((p_1)_\#\) is an isomorphism on the
center of \(P_2(T)\), we have
\(\bar c w\bar c^{-1}=z^{-1}\) and \(\bar c z\bar c^{-1}=w\).
Also, \(\bar c B\bar c^{-1}=[y^{-1},x^{-1}]=x^{-1}Bx\).
By the relations on \(x,y,w,z\), the elements \(\bar c\sigma\bar c^{-1}\)
and \(x^{-1}\sigma x\) induce the same conjugation on \(P_2(T)\).
Using \(\bar c\sigma\bar c^{-1}=x^{-1}\sigma x\), we rewrite
\eqref{eq:tau14-psi} as
\begin{equation}
\left\{
\begin{aligned}
P_2(\sigma P_1\sigma^{-1})&=P_1(\sigma P_2\sigma^{-1}),\\
P_3(\bar c P_1\bar c^{-1})x^{-1}&=P_2(\sigma P_3x^{-1}\sigma^{-1}),\\
P_3(\bar c P_2\bar c^{-1})x^{-1}&=B^{-1}(\sigma P_1^{-1}P_3x^{-1}\sigma^{-1}).
\end{aligned}
\right.
\label{eq:tau14-braids}
\end{equation}
Since \(\varphi=\psi\circ\kappa\), the equality \((p_1)_\#\circ\varphi=f_\#\) gives
\begin{equation}
\left\{
\begin{aligned}
(p_1)_\#(P_1\sigma P_2\sigma^{-1}B)&=\alpha^r\beta^s,\\
(p_1)_\#(\sigma P_1^{-1}P_2\sigma^{-1})&=\alpha^{-s}\beta^r,\\
(p_1)_\#(P_3)&=\alpha^u\beta^v.
\end{aligned}
\right.
\label{eq:tau14-compatibility}
\end{equation}

Write \(P_i=(x^{a_i}y^{b_i}A_i;m_i,n_i)\) as in Lemma \ref{lemma-gamma}.
Projecting the first equation of \eqref{eq:tau14-braids} onto
\(\mathbb Z\oplus\mathbb Z\) gives \(a_1=a_2\) and \(b_1=b_2\).
Abelianizing the free parts in the second equation gives
\begin{equation}
2(a_3-1)=a_1-b_1,\qquad 2b_3=a_1+b_1.
\label{eq:tau14-exponents}
\end{equation}
From \eqref{eq:tau14-compatibility}, we have
\[
\begin{aligned}
m_1+m_2+a_1&=-r, & n_1+n_2+b_1&=s,\\
m_2-m_1&=s, & n_2-n_1&=r,\\
m_3&=-u, & n_3&=v.
\end{aligned}
\]
Thus \(a_1=-r-s-2m_1\) and \(b_1=s-r-2n_1\).

If \(r+s\) is even, so are \(a_1\) and \(b_1\). Conjugating each \(Z_i\) by
\(x^{-a_1/2}y^{-b_1/2}\) preserves \eqref{eq:tau14-compatibility} and sets
\(a_1=b_1=a_2=b_2=0\), since the free part of \(\sigma X\sigma^{-1}\)
has exponent sums opposite to those of \(X\in F(x,y)\).
By \eqref{eq:tau14-exponents}, \(a_3=1\) and \(b_3=0\).
The free parts of \(P_1,P_2,P_3x^{-1}\) now lie in the normal closure of \(B\).
Since $\mathcal{E}$ is invariant under conjugation by \(\sigma\) and \(\bar c\),
applying $\mathcal{E}$ to the free parts of the last two equations of
\eqref{eq:tau14-braids} gives
\begin{equation}
\mathcal{E}(A_1)=\mathcal{E}(A_2),\qquad \mathcal{E}(A_2)=-1-\mathcal{E}(A_1),
\label{eq:tau14-obstruction}
\end{equation}
a contradiction.
If \(r+s\) is odd, let
\[
\begin{aligned}
P_1&=\left(y^{-1}x^{-1};\frac{1-r-s}{2},\frac{1+s-r}{2}\right),\\
P_2&=\left(y^{-1}x^{-1};\frac{1-r+s}{2},\frac{1+r+s}{2}\right),\\
P_3&=(y^{-1}x;-u,v).
\end{aligned}
\]
In the free factor, the first equation of \eqref{eq:tau14-braids} holds
because \(P_1\) and \(P_2\) have the same free part, and both sides of
each of the last two equations reduce to \(x^{-1}\).
In the central factor, the first equation holds because
\((a_1,b_1)=(a_2,b_2)=(-1,-1)\). The last two equations reduce to
\((n_1,-m_1)=(m_2,n_2-1)\) and \((n_2,-m_2)=(1-m_1,-n_1)\).
These equalities and \eqref{eq:tau14-compatibility} follow from the chosen
exponents.

Thus, by Theorem \ref{mainborsuk_braid}, \(\delta\) has the Borsuk--Ulam property with respect to \(\tau_{14}\) if and only if \(r+s\) is even.

\

Item {\bf (4.1)}  We have $MA_{\tau_{15}}\simeq MA$, and 
 from Section \ref{section-presentations} 
$$ \pi_{1}(MA,<x_{1},0>) = <\alpha, \beta,c| \alpha \beta \alpha^{-1} \beta^{-1} = 1, c\alpha c^{-1} = \alpha, 
c \beta c^{-1} =\beta^{-1}>, $$
$$\pi_{1}(MA_{\tau_{15}}, \overline{<x_{1},0>}) = <a, b , \hat{c}| a b a^{-1} b^{-1} = 1, \hat{c} a \hat{c}^{-1} = a, 
\hat{c} b \hat{c}^{-1} =  b^{-1}>. $$

In this case we take  the epimorphisms
$$ \theta_{\tau_{15}}: \left \{ \begin{array}{l}
	a \mapsto \bar{1} \\
	b \mapsto \bar{0} \\
	\hat{c} \mapsto \bar{0} \\
\end{array} \right.
$$
and $\kappa : \pi_{1}(MA, <x_{1},0>) \rightarrow \pi_{1}(MA_{\tau_{15}}, \overline{<x_{1},0>})$ 
$$ \kappa: \left \{\begin{array}{l}
	\alpha \mapsto a^{2} \\
	\beta \mapsto b \\
	c \mapsto \hat{c} \\
\end{array} \right.
$$
to study the Diagram \ref{diag_borsuk_braid}. By presentations of $\pi_{1}(MA_{\tau_{15}}, \overline{<x_{1},0>}),$ $P_{2}(MA_{S^{1}})$ and $B_{2}(MA_{S^{1}}),$ there exists a homomorphism 
$\psi$ in the Diagram \ref{diag_borsuk_braid}, which makes it commutative, if and only if there are elements 
$Z_{1}, Z_{2},Z_{3} \in B_{2}(MA_{S^{1}}) $ such that 
\begin{equation} \left \{\begin{array}{l}
\psi(a) = Z_{1}, \\
\psi(b) = Z_{2}, \\
\psi(\hat{c}) = Z_{3},  \\
\psi(aba^{-1}b^{-1}) = 1, \\
\psi(\hat{c}a \hat{c}^{-1}) = \psi(a) , \\
\psi(\hat{c} b \hat{c}^{-1}) = \psi(b^{-1}). \\ 
	\end{array} \right.
\end{equation}
where $Z_{1} = P_{1}\sigma,$ $Z_{2} = P_{2},$  $Z_{3} = P_{3}\bar{c},$ and $P_{1},P_{2},P_{3} \in P_{2}(T)$. 
The defining relations for $\psi$ implies that the system above is  equivalent to the system 
%existence of elements 
%$P_{1},P_{2},P_{3} \in P_{2}(T)$ such that
%that is, there exists a homomorphism $\psi$ in the Diagram %\ref{diag_borsuk_braid}, which makes it commutative,
%if and only if there are elements 
%$P_{1},P_{2},P_{3} \in P_{2}(T)$ such that

%\begin{equation} \label{systemII3-1.1.1} \left \{\begin{array}{l}
%P_{2}P_{1} =  P_{1} \sigma P_{2} \sigma^{-1}, \\
%P_{3} \bar{c} P_{1} \sigma = P_1 \sigma  P_{3} \bar{c}  , \\
%P_{3} \bar{c} P_{2} \bar{c}^{-1} P_3^{-1}= P_{2}^{-1}. \\ 
%	\end{array} \right.
%\end{equation}

%\textcolor{red}{W!19!Oct    Melhor escrever a equação acima da seguinte forma:

\begin{equation}\label{systemII3-4.1}
\left\{\begin{array}{l}
P_1(\sigma P_2\sigma^{-1})=P_2P_1,\\
P_3(\bar{c} P_1 \bar{c}^{-1})B^{-1}(\sigma P_3^{-1}\sigma^{-1})=P_1,\\
P_3(\bar{c}P_2\bar{c}^{-1})P_3^{-1}=P_2^{-1}.
\end{array}\right.
\end{equation}
%Pois vai aparecer um $B^{-1}$ e isso interfere na equação. Precisa agora olhar se isso produz a equação 26. Acho que 26 tambem e do %caso antigo. Vou remover do azul em diante que voce escreveu. Acho tambem que está faltando um ''B'' na primeira equação do sistema 25. }

%The homomorphism $\varphi=\psi\circ\kappa$ is given by
%\[
%\left\{\begin{array}{l}
%\varphi(\alpha)=Z_1^2=(P_1\sigma)^2\\
%\varphi(\beta)=Z_2=P_2 \\
%\varphi(c)=Z_3=P_3\bar c.
%\end{array}\right.
%\]
%Thus the compatibility condition $(p_1)_\#\circ\varphi=f_\#$ becomes
%\begin{equation}\label{equationII3-4.2}
%\left\{\begin{array}{l}
%(p_1)_\#(P_1(\sigma P_1 \sigma^{-1}))=\alpha^r\\
%(p_1)_\#(P_2)=\beta^t\\
%(p_1)_\#(P_3)=\alpha^u\beta^v
%\end{array}\right.
%\end{equation}
The homomorphism $\varphi=\psi\circ\kappa$ is given by
\[
\left\{\begin{array}{l}
\varphi(\alpha)=Z_1^2=P_1\sigma P_1\sigma^{-1}B\\
\varphi(\beta)=Z_2=P_2\\
\varphi(c)=Z_3=P_3\bar c.
\end{array}\right.
\]
Given a homotopy class $\delta = [f] \in [MA; MA]_{S^{1}}$  we have $f_{\#}(\alpha) = \alpha^{r},$ 
$f_{\#}(\beta) = \beta^{t}$ and $f_{\#}(c) = \alpha^{u} \beta^{v}c.$.  Thus the compatibility condition $(p_1)_\#\circ\varphi=f_\#$ becomes
%Given a homotopy class $\delta = [f] \in [MA; MA]_{S^{1}}$  we have $f_{\#}(\alpha) = \alpha^{r},$ 
%$f_{\#}(\beta) = \beta^{t}$ and $f_{\#}(c) = \alpha^{u} \beta^{v}c.%$ Suppose that there exists a solution in the System 
%\eqref{systemII4-4.1}. In this case we must have;

%\begin{equation} \label{equationII3-1.1.1} 
%	\left \{\begin{array}{l}
%		p_{1\#}( P_{1} \sigma P_1 \sigma^{-1}) = \alpha^{r}, \\
%		p_{1\#}( P_{2}) = \beta^{t}, \\
%		p_{1\#}( P_{3}) = \alpha^{u} \beta^{v}. \\ 
%	\end{array} \right.
%\end{equation}

\begin{equation}\label{equationII3-4.1} 
	\left \{\begin{array}{l}
		p_{1\#}( P_{1} \sigma P_1 \sigma^{-1} B) = \alpha^{r}, \\
		p_{1\#}( P_{2}) = \beta^{t}, \\
		p_{1\#}( P_{3}) = \alpha^{u} \beta^{v}. \\ 
	\end{array} \right.
\end{equation}

%Veja se não errei.}

 If $r=2a+1$, an odd integer, let  $P_1=xB^{-1}w^{-a-1}$, $P_2=z^t$ and $P_3=w^{-u}z^v$. Then we have that $\sigma P_1\sigma^{-1}=
 \sigma xB^{-1}w^{-a-1} \sigma^{-1}= Bx^{-1}wB^{-1}w^{-a-1}= Bx^{-1}B^{-1}w^{-a}$. Therefore  $P_1\sigma P_1 \sigma^{-1} B=
 xB^{-1}w^{-a-1}B x^{-1}B^{-1}w^{-a}B= xB^{-1}B x^{-1}B^{-1}Bw^{-2a-1}=w^{-2a-1}$. Therefore, the 3 equations in (24) hold. It remain to verify that the 3 equation in (23) also holds.   The first equetion is clear because $P_3$ belong to the center and $\sigma$ commutes with $w$ an $z$. The third equation is also clear because $\bar c$ anti commute  with $z$. It remains to verify the second equation. Since $P_3$ belongs to the center the validity of equation is equivalent to  validity of the equation  
 $(\bar{c} P_1 \bar{c}^{-1})B^{-1}=P_1,$ which is the same as 
 $\bar c xB^{-1}w^{-a-1} \bar c^{-1}B^{-1}= xB^{-1}w^{-a-1}$ or 
 .   $\bar c xB^{-1}\bar c^{-1}= x$. But this equality follows from the relations of the group  $\bar c x\bar c^{-1}= xB^{-1}$ and 
 $\bar c B\bar c^{-1}= B^{-1}$. 

 Now we suppose that $r=2a$ and there exists braids $P_1$, $P_2$ and $P_3$ in $P_2(T^2)$ that satisfies (\ref{systemII3-4.1}) and (\ref{equationII3-4.1})
 %{\bf !!! V !!! arrumar os labels e refs}. 
 Using the normal form, we have
$$P_1 = x^{m_1} y^{n_1} A_1 w^{r_1} z^{s_1} \text{ and } P_3 = x^{m_3} y^{n_3} A_3 w^{r_3} z^{s_3}.$$
The first and third equations of (\ref{equationII3-4.1}) involve

$$\alpha^{r} = \alpha^{2a} = (p_1)_\# (P_1 \sigma P_1 \sigma^{-1}) 
= \alpha^{-r_1} \beta^{s_1} \alpha^{-m_1} \beta^{n_1}  \alpha^{-r_1} \beta^{s_1},$$

$$\alpha^u \beta^v = (p_1)_\# (P_3) = \alpha^{-r_3} \beta^{s_3}$$
and therefore
$$P_1 =  x^{-2a -2r_1} y^{-2 s_1} A_1 w^{r_1} z^{s_1}
\text{ and } P_3 = x^{m_3} y^{n_3} A_3 w^{-u} z^{v}.$$
The second equation of (\ref{systemII3-4.1}) is equivalent to 
$$P_3 (cP_1 c^{-1}) = P_1 (\sigma P_3 \sigma^{-1}) B.$$ 
Projecting the above equation in $F[w] \oplus F[z]$ we obtain
$$w^{-u} z^{v} w^{r_1} z^{-s_1} = w^{r_1} z^{s_1} w^{m_3} z^{n_3} w^{-u} z^{v}.$$
So $P_3 = y^{-2s_1} A_3 w^{-u} z^{v}$. Let us replace  the value of  $P_1$ and $P_3$ to  the previous equation, project onto $F_2[x,y]$ and write the result in normal form both sides of the equation.  

\begin{align*}
P_3 (c P_1 c^{-1})  = & y^{-2 s_1} A_3 (x B^{-1})^{-2a-2r_1} (B y^{-1} B^{-1})^{-2s_1} c A_1 c^{-1} \\
 = & x^{-2a-2r_1} [x^{2a + 2r_1}, y^{-2s_1}] 
\left ( y^{-2s_1} \left( x^{2a+2r_1} \left( A_3 \left( (x B^{-1})^{-2a-2r_1} x^{2a + 2r_1} \right) \right)  x^{-2a-2r_1} 
\right) y^{2s_1}\right )
%\left(y^{-2s_1} B  y^{2s_1} 
%\right) 
\\
& B^{-1} (c A_1 c^{-1})
& \\
P_1 (\sigma P_3 \sigma^{-1} ) B = & x^{-2a - 2r_1} y^{-2 s_1} A_1 (B y^{-1})^{-2s_1} \sigma A_3 \sigma^{-1} B \\
= & x^{-2a -2 r_1} \left( y^{-2s_1} A_1 y^{2s_1} \right) \left( y^{-2s_1} \left( B y^{-1} \right)^{-2 s_1} \right) \left(  \sigma A_3 \sigma^{-1} \right) B 
\end{align*}

%{\bf !!! V !!! a parte final da prova certamente precisa ser %melhorada, só coloquei a matemática. Acredito que algumas %informações devem ser mudadas de lugar e referenciadas}

The equation $P_3 (c P_1 c^{-1})  =P_1 (\sigma P_3 \sigma^{-1} ) B $ with the left-hand and right-hand sides 
written as above after cancel the term  $x^{-2a-2r_1}$ we obtain an equation  in  the commutator subgroup.

%nas fórmulas anteriores, todo o restante pertence ao subgrupo dos %comutadores.

Let $\mathcal{E}: << B >> \to \mathbb{Z}$ be the homomorphism defined in the generators by $\mathcal{E}(B_{q,s}) = 1$ for all $q,s \in \mathbb{Z}$ $(B_{q,s} = y^q x^s B x^{-s} y^{-q})$, see Lemma \ref{lemma-epsilon}. The function $\mathcal{E}$ satisfies the following properties:\\ 
i) $\mathcal{E}( \sigma A \sigma^{-1}) = \mathcal{E}(A)$\\
ii) $\mathcal{E}( c A c^{-1}) = - \mathcal{E}(A)$\\
iii) $\mathcal{E}$ is invariant by conjugation by powers of $x$ and  $y$.\\ 
iv) $\mathcal{E}$ of a commutator and the remaining factors which appear in the expression above is in Lemma \ref{lemma-epsilon}.
We claim that  $\mathcal{E}(y^{l} (By^{-1})^l)=l$. Note that 

$y^{l+1}(B y^{-1})^{l+1} = y \left( y^l (B y^{-1})^l \right) y^{-1} \left( y (B y^{-1}) \right) $. So using induction and the fact that $\mathcal{E}$ satisfies the properties above, the result follows. 
Similar formulas hold if we replace $y$  by $y^{-1}$ of  by $x^{\pm 1}$.  
$\mathcal{E}( y^{l} (By^{-1})^l ) = l$
Applying $\mathcal{E}$ in both sides, we obtain
 $$(2a+2r_1)(2s_1) + \mathcal{E}(A_3) + 2r_1 + 2a+ 1 -1 +\mathcal{E}(A_1) = \mathcal{E}(A_1) -2s_1 + \mathcal{E}(A_3) + 1$$
 which is a contradiction (odd integer number = even integer number).

 %Using the expressions for $P_1,P_2$ and $P_3$ given in Lemma 
 %\ref{lemma-gamma} and projecting the equations of System 
 %\eqref{systemII4-4.1} in the subgroup $\mathbb{Z} \oplus \mathbb{Z}$ of $P_{2}(T)$ we obtain: \textcolor{red}{acho que o sistem abaixo tem que ser refeito pois so copiei de um exmplo acima}

%\begin{equation} \label{equationII3-1.1.1-2} \left \{\begin{array}{l}
%P_{1} = (x^{-2a-2r_1}y^{-2s_1}A_{1}; -r_1, s_1), \\
%P_{2} = (x^{m_2}y^{n-2}A_{2}; 0, t), \\ 
%P_{3} = (x^{m_3}y^{n_3} A_{3}; -u, v). \\
%	\end{array} \right.
%\end{equation}

\

Item {\bf (4.2)} We have $MA_{\tau_{16}}\simeq MA$, and  from Section \ref{section-presentations}
$$
\pi_1(MA_{\tau_{16}},\overline{<x_1,0>})
 =\langle a,b,\hat c\mid [a,b]=1,\ \hat c a\hat c^{-1}=a,
 \ \hat c b\hat c^{-1}=b^{-1}\rangle.
$$

In this case we take  the epimorphism
$$ \theta_{\tau_{16}}: \left \{ \begin{array}{l}
	a \mapsto \bar{0} \\
	b \mapsto \bar{1} \\
	\hat{c} \mapsto \bar{0} \\
\end{array} \right.
$$
and $\kappa : \pi_{1}(MA, <x_{1},0>) \rightarrow \pi_{1}(MA_{\tau_{15}}, \overline{<x_{1},0>})$ 
$$ \kappa: \left \{\begin{array}{l}
	\alpha \mapsto a \\
	\beta \mapsto b^{2} \\
	c \mapsto \hat{c} \\
\end{array} \right.
$$
to study the Diagram \ref{diag_borsuk_braid}. By presentations of $\pi_{1}(MA_{\tau_{16}}, \overline{<x_{1},0>}),$ $P_{2}(MA_{S^{1}})$ and $B_{2}(MA_{S^{1}}),$ there exists a homomorphism 
$\psi$ in the Diagram \ref{diag_borsuk_braid}, which makes it commutative, if and only if there are elements 
$Z_{1}, Z_{2},Z_{3} \in B_{2}(MA_{S^{1}}) $ such that 

%$$\theta_{\tau_{16}}(a)=\bar 0,\qquad \theta_{\tau_{16}}(b)=\bar 1,%\qquad \theta_{\tau_{16}}(\hat c)=\bar 0,$$ and
%$$\kappa(\alpha)=a,\qquad \kappa(\beta)=b^2,\qquad \kappa(c)=\hat %c.$$
%The homomorphism
%$\psi:\pi_1(MA_{\tau_{16}})\to B_2(MA)_{S^1}$ must satisfy
\begin{equation}\label{psi-4.2}
\left\{\begin{array}{l}
\psi(a)=Z_1 \\
\psi(b)=Z_2 \\
\psi(\hat c)=Z_3\\
\psi(aba^{-1}b^{-1})=1 \\
\psi(\hat c a\hat c^{-1})=\psi(a) \\
\psi(\hat c b\hat c^{-1})=\psi(b^{-1})
\end{array}\right.
\end{equation}
where $ Z_1=P_1, \, Z_2=P_2\sigma, \, Z_3=P_3\bar c, \, P_1,P_2,P_3\in P_2(T).$ The defining relations for $\psi$ implies that the system above is  equivalent to the system
%existence of elements 
%$P_{1},P_{2},P_{3} \in P_{2}(T)$ such that
\begin{equation}\label{systemII3-4.2}
\left\{\begin{array}{l}
P_1P_2=P_2 (\sigma P_1 \sigma^{-1}) \\
P_3 (\bar{c} P_1 \bar{c}^{-1}) P_3^{-1}=P_1\\
P_3 ( \bar{c} P_2\bar{c}^{-1})B^{-1} (\sigma P_3^{-1} \sigma^{-1})=B^{-1}(\sigma P_2^{-1}\sigma^{-1}) 
\end{array}\right.
\end{equation}
The homomorphism $\varphi=\psi\circ\kappa$ is given by
\[
\left\{\begin{array}{l}
\varphi(\alpha)=Z_1=P_1\\
\varphi(\beta)=Z_2^2=P_2 (\sigma P_2 \sigma^{-1})B\\
\varphi(c)=Z_3=P_3\bar c.
\end{array}\right.
\]
Given a homotopy class $\delta = [f] \in [MA; MA]_{S^{1}}$  we have $f_{\#}(\alpha) = \alpha^{r},$ 
$f_{\#}(\beta) = \beta^{t}$ and $f_{\#}(c) = \alpha^{u} \beta^{v}c.$.  Thus the compatibility condition $(p_1)_\#\circ\varphi=f_\#$ becomes
\begin{equation}\label{equationII3-4.2}
\left\{\begin{array}{l}
(p_1)_\#(P_1)=\alpha^r\\
(p_1)_\#(P_2(\sigma P_2 \sigma^{-1})B)=\beta^t\\
(p_1)_\#(P_3)=\alpha^u\beta^v
\end{array}\right.
\end{equation}

Using the expressions for $P_1,P_2$ and $P_3$ given in Lemma \ref{lemma-gamma} and projecting the equations of System \eqref{systemII3-4.2} in the subgroup $\mathbb{Z} \oplus \mathbb{Z}$ of $P_{2}(T)$ we obtain; $a_1 = b_1 = n_1 = 0,$ $m_1  = -r,$ $a_2 = -2m_2,$ $b_2 = t-2n_2,$ $a_3 = 0,$ $b_3 = b_2,$ $m_3 = -u$ and $n_3 = v.$ Thus we have;
\begin{equation} 
	\left \{\begin{array}{l}
		P_{1} = (A_{1}; -r, 0) \\
		P_{2} = (x^{-2m_2} y^{t-2n_2} A_{2}; m_2, n_2) \\ 
		P_{3} = (y^{t-n_2} A_{3}; -u, v) \\
	\end{array} \right.
\end{equation} 

Let $\varepsilon\in\{0,1\}$ be determined by $\varepsilon\equiv t\pmod 2$ and put $q=(t-\varepsilon)/2$. Using Proposition \ref{prop-conjugations} is not difficulty to see that
$$P_1=(1;-r,0),\qquad P_2=(y^{\varepsilon};0,q), \qquad P_3=(y^{\varepsilon}B^{-1};-u,v)$$
satisfy \eqref{systemII3-4.2} and \eqref{equationII3-4.2}.
Thus the required homomorphisms in the Borsuk--Ulam braid diagram exist for every choice of $r,t,u,v$. Hence no homotopy class $\delta$ has the Borsuk--Ulam property with respect to $\tau_{16}$.

\

Item {\bf (4.3)}  We have $MA_{\tau_{17}}\simeq MB$, and  from Section \ref{section-presentations}
%From Section \ref{section-presentations} we can write;
$$ \pi_{1}(MA,<x_{1},0>) = <\alpha, \beta,c| \alpha \beta \alpha^{-1} \beta^{-1} = 1, c\alpha c^{-1} = \alpha, 
c \beta c^{-1} =\beta^{-1}>, $$
$$\pi_{1}(MA_{\tau_{17}}, \overline{<x_{1},0>}) = <a, b , \hat{c}| a b a^{-1} b^{-1} = 1, \hat{c} a \hat{c}^{-1} = a, 
\hat{c} b \hat{c}^{-1} = a b^{-1}>. $$

In this case we take  the epimorphism
%We can consider the epimorphisms:
$$ \theta_{\tau_{17}}: \left \{ \begin{array}{l}
	a \mapsto \bar{0} \\
	b \mapsto \bar{1} \\
	\hat{c} \mapsto \bar{0} \\
\end{array} \right.
$$
and $\kappa : \pi_{1}(MA, <x_{1},0>) \rightarrow \pi_{1}(MA_{\tau_{17}}, \overline{<x_{1},0>})$ 
$$ \kappa: \left \{\begin{array}{l}
	\alpha \mapsto a^{-1} \\
	\beta \mapsto a^{-1}b^{2} \\
	c \mapsto \hat{c} \\
\end{array} \right.
$$
to study the Diagram \ref{diag_borsuk_braid}. By presentations of $\pi_{1}(MA_{\tau_{17}}, \overline{<x_{1},0>}),$ $P_{2}(MA_{S^{1}})$ and $B_{2}(MA_{S^{1}}),$ there exists a homomorphism 
$\psi$ in the Diagram \ref{diag_borsuk_braid}, which makes it commutative, if and only if there are elements 
$Z_{1}, Z_{2},Z_{3} \in B_{2}(MA_{S^{1}}) $ such that 
\begin{equation} \left \{\begin{array}{l}
\psi(a) = Z_{1}, \\
\psi(b) = Z_{2}, \\
\psi(\hat{c}) = Z_{3},  \\
\psi(aba^{-1}b^{-1}) = 1, \\
\psi(\hat{c}a \hat{c}^{-1}) = \psi(a) , \\
\psi(\hat{c} b \hat{c}^{-1}) = \psi(ab^{-1}). \\ 
	\end{array} \right.
\end{equation}
where $Z_{1} = P_{1},$ $Z_{2} = P_{2}\sigma,$  $Z_{3} = P_{3}\bar{c},$ and $P_{1},P_{2},P_{3} \in P_{2}(T).$ 
The defining relations for $\psi$ implies that the system above is  equivalent to the system

%that is, there exists a homomorphism $\psi$ in the Diagram %\ref{diag_borsuk_braid}, which makes it commutative,
%if and only if there are elements 
%$P_{1},P_{2},P_{3} \in P_{2}(T)$ such that

%\begin{equation} \label{systemII3-1.1.1} \left \{\begin{array}{l}
%P_{2}P_{1} =  P_{1} \sigma P_{2} \sigma^{-1}, \\
%P_{3} \bar{c} P_{1} \sigma = P_1 \sigma  P_{3} \bar{c}  , \\
%P_{3} \bar{c} P_{2} \bar{c}^{-1} P_3^{-1}= P_{2}^{-1}. \\ 
%	\end{array} \right.
%\end{equation}

%\textcolor{red}{W!19!Oct    Melhor escrever a equação acima da seguinte forma:

\begin{equation}\label{systemII3-4.3}
\left\{\begin{array}{l}
P_2(\sigma P_1\sigma^{-1})=P_1P_2,\\
P_3(\bar{c} P_1 \bar{c}^{-1})= P_1P_3,\\
P_3(\bar{c}P_2\bar{c}^{-1})\sigma^{-1} P_3^{-1}P_2\sigma=P_1.
\end{array}\right.
\end{equation}
%Pois vai aparecer um $B^{-1}$ e isso interfere na equação. Precisa agora olhar se isso produz a equação 26. Acho que 26 tambem e do %caso antigo. Vou remover do azul em diante que voce escreveu. Acho tambem que está faltando um ''B'' na primeira equação do sistema 25. }
The homomorphism $\varphi=\psi\circ\kappa$ is given by
\[
\left\{\begin{array}{l}
\varphi(\alpha)=Z_1^{-1}=P_1^{-1}\\
\varphi(\beta)=Z_1^{-1}Z_2^2=P_1^{-1}P_2 (\sigma P_2 \sigma^{-1})B\\
\varphi(c)=Z_3=P_3\bar c.
\end{array}\right.
\]
Given a homotopy class $\delta = [f] \in [MA; MA]_{S^{1}}$  we have $f_{\#}(\alpha) = \alpha^{r},$ 
$f_{\#}(\beta) = \beta^{t}$ and $f_{\#}(c) = \alpha^{u} \beta^{v}c.$.  Thus the compatibility condition $(p_1)_\#\circ\varphi=f_\#$ becomes
%Given a homotopy class $\delta = [f] \in [MA; MA]_{S^{1}}$  we have $f_{\#}(\alpha) = \alpha^{r},$ 
%$f_{\#}(\beta) = \beta^{t}$ and $f_{\#}(c) = \alpha^{u} \beta^{v}c.$ Suppose that there exists a solution in the System 
%\eqref{systemII3-1.1.1}. In this case we must have; 

%\begin{equation} \label{equationII3-1.1.1} 
%	\left \{\begin{array}{l}
%		p_{1\#}( P_{1} \sigma P_1 \sigma^{-1}) = \alpha^{r}, \\
%		p_{1\#}( P_{2}) = \beta^{t}, \\
%		p_{1\#}( P_{3}) = \alpha^{u} \beta^{v}. \\ 
%	\end{array} \right.
%\end{equation}

\begin{equation}\label{equationII3-4.3} 
	\left \{\begin{array}{l}
		p_{1\#}( P_1^{-1}) = \alpha^{r}, \\
		p_{1\#}( P_1^{-1}P_{2}\sigma P_2\sigma^{-1}B) = \beta^{t}, \\
		p_{1\#}( P_{3}) = \alpha^{u} \beta^{v}. \\ 
	\end{array} \right.
\end{equation}

Write $t=2a+i$, where $a\in\mathbb Z$ and $i\in\{0,1\}$, and set
\[
P_1=w^r,\qquad
P_2=(yB^{-1})^i x^r B^{-i}z^a,\qquad
P_3=y^iB^{-1}w^{-u}z^v.
\]
Since $p_{1\#}(w)=\alpha^{-1}$, $p_{1\#}(z)=\beta$, and
$p_{1\#}$ sends $x$, $y$, and $B$ to the identity, then \eqref{equationII3-4.3} holds.
The first two equations of \eqref{systemII3-4.3} follow because $P_1=w^r$
is central in $P_2(T)$ and both $\sigma$ and $\bar c$ commute with $w$.
Since $\sigma^2=B$, the third equation is equivalent to
\[
P_3(\bar cP_2\bar c^{-1})
   =P_1B^{-1}\sigma P_2^{-1}P_3\sigma^{-1}B.
\]
By Proposition \ref{prop-conjugations} and the identities
\[
y^iB^{-1}(By^{-1})^i=B^{i-1},
\qquad
(By^{-1}zB^{-1})^{-i}(By^{-1}z)^i=B^i
\qquad (i\in\{0,1\}),
\]
the two sides simplify to
\[
\begin{aligned}
P_3(\bar cP_2\bar c^{-1})
   &=B^{i-1}(xB^{-1})^rB^i w^{-u}z^{v-a},\\
P_1B^{-1}\sigma P_2^{-1}P_3\sigma^{-1}B
   &=B^{i-1}(Bx^{-1})^{-r}B^i w^{-u}z^{v-a}.
\end{aligned}
\]
These expressions agree because $(Bx^{-1})^{-1}=xB^{-1}$.
Thus \eqref{systemII3-4.3} and \eqref{equationII3-4.3} have a common
solution for every choice of $r,t,u,v$. By Theorem \ref{mainborsuk_braid}, no homotopy
class $\delta$ has the Borsuk--Ulam property with respect to $\tau_{17}$.

Item {\bf (5.1)}. We have $MA_{\tau_{18}}\simeq MB_{18}$, and from
Section \ref{section-presentations}
\[
\pi_1(MA,<x_1,0>)=
<\alpha,\beta,c\mid[\alpha,\beta]=1,\ c\alpha c^{-1}=\alpha,
\ c\beta c^{-1}=\alpha\beta^{-1}>,
\]
\[
\pi_1(MA_{\tau_{18}},\overline{<x_1,0>})=
<a,b,\hat c\mid[a,b]=1,\ \hat c a\hat c^{-1}=a,
\ \hat c b\hat c^{-1}=b^{-1}>.
\]
In this case we take the epimorphism
\[
\theta_{\tau_{18}}:\left\{\begin{array}{l}
a\mapsto\bar1,\\
b\mapsto\bar1,\\
\hat c\mapsto\bar0
\end{array}\right.
\]
and $\kappa:\pi_1(MA,<x_1,0>)\to
\pi_1(MA_{\tau_{18}},\overline{<x_1,0>})$ given by
\[
\kappa:\left\{\begin{array}{l}
\alpha\mapsto a^2,\\
\beta\mapsto ab,\\
c\mapsto\hat c
\end{array}\right.
\]
to study the Diagram \ref{diag_borsuk_braid}. By presentations of
$\pi_1(MA_{\tau_{18}},\overline{<x_1,0>})$, $P_2(MA_{S^1})$ and
$B_2(MA_{S^1})$, there exists a homomorphism $\psi$ in the Diagram
\ref{diag_borsuk_braid}, which makes it commutative, if and only if
there are elements $Z_1,Z_2,Z_3\in B_2(MA_{S^1})$ such that
\begin{equation}\label{eq:tau18-psi}
\left\{\begin{array}{l}
\psi(a)=Z_1,\\
\psi(b)=Z_2,\\
\psi(\hat c)=Z_3,\\
\psi(aba^{-1}b^{-1})=1,\\
\psi(\hat c a\hat c^{-1})=\psi(a),\\
\psi(\hat c b\hat c^{-1})=\psi(b^{-1}).
\end{array}\right.
\end{equation}
Write $Z_1=P_1\sigma$, $Z_2=P_2\sigma$, and $Z_3=P_3\bar c$, where
$P_1,P_2,P_3\in P_2(T)$. Since $\bar c\sigma\bar c^{-1}=\sigma^{-1}$,
the relations in \eqref{eq:tau18-psi} are equivalent to
\begin{equation}\label{systemII3-5.1}
\left\{\begin{aligned}
P_1(\sigma P_2\sigma^{-1})&=P_2(\sigma P_1\sigma^{-1}),\\
P_3(\bar cP_1\bar c^{-1})&=P_1(\sigma P_3\sigma^{-1})B,\\
P_3(\bar cP_2\bar c^{-1})&=\sigma^{-1}P_2^{-1}P_3\sigma.
\end{aligned}\right.
\end{equation}
The homomorphism $\varphi=\psi\circ\kappa$ is given by
\[
\left\{\begin{array}{l}
\varphi(\alpha)=Z_1^2=P_1\sigma P_1\sigma^{-1}B,\\
\varphi(\beta)=Z_1Z_2=P_1\sigma P_2\sigma^{-1}B,\\
\varphi(c)=Z_3=P_3\bar c.
\end{array}\right.
\]
Given a homotopy class $\delta=[f]\in[MA;MA]_{S^1}$ we have
$f_{\#}(\alpha)=\alpha^r$, $f_{\#}(\beta)=\alpha^s\beta^{r-2s}$,
and $f_{\#}(c)=\alpha^u\beta^v c$. Thus the compatibility condition
$(p_1)_\#\circ\varphi=f_\#$ becomes
\begin{equation}\label{equationII3-5.1}
\left\{\begin{aligned}
(p_1)_\#(P_1\sigma P_1\sigma^{-1}B)&=\alpha^r,\\
(p_1)_\#(P_1\sigma P_2\sigma^{-1}B)&=\alpha^s\beta^{r-2s},\\
(p_1)_\#(P_3)&=\alpha^u\beta^v.
\end{aligned}\right.
\end{equation}
Write $P_i=(x^{a_i}y^{b_i}A_i;m_i,n_i)$ as in Lemma
\ref{lemma-gamma}. Projecting \eqref{equationII3-5.1} and the first two
equations of \eqref{systemII3-5.1} onto $\mathbb Z\oplus\mathbb Z$, we obtain
\begin{equation}\label{eq:tau18-exponents}
\begin{gathered}
a_1=a_2=-r-2m_1,\qquad b_1=b_2=-2n_1,\\
m_2=m_1+r-s,\qquad n_2=n_1+r-2s,\\
(m_3,n_3)=(-u,v),\qquad (a_3,b_3)=(-n_1,-2n_1).
\end{gathered}
\end{equation}

If $r$ is even, then $a_1,b_1$ are even. Conjugating each $Z_i$ by
$x^{-a_1/2}y^{-b_1/2}$, we may assume $a_1=b_1=a_2=b_2=0$.
Indeed, conjugation of $P_i\sigma$, $i=1,2$, by a word in $F(x,y)$
adds twice its exponent sums to those of the free part of $P_i$ and
preserves \eqref{equationII3-5.1}, since $F(x,y)\subseteq\ker(p_1)_\#$.
By \eqref{eq:tau18-exponents}, $n_1=a_3=b_3=0$ as well. Hence the free
parts of $P_1,P_3$ lie in the normal closure of $B$.
Conjugation by $\sigma$ fixes $B$, whereas conjugation by $\bar c$ sends
$B$ to $B^{-1}$. Applying $\mathcal E$ to the free parts of the second
equation of \eqref{systemII3-5.1}, we obtain
\[
\mathcal E(A_3)-\mathcal E(A_1)
=\mathcal E(A_1)+\mathcal E(A_3)+1,
\]
a contradiction.

If $r$ is odd, take
\[
P_1=\left(x^{-1};\frac{1-r}{2},0\right),\qquad
P_2=\left(x^{-1};\frac{1+r-2s}{2},r-2s\right),\qquad
P_3=(1;-u,v).
\]
By Proposition \ref{prop-conjugations}, both sides of the first equation
of \eqref{systemII3-5.1} are $B^{-1}w^{-s}z^{r-2s}$. Both sides of the
second equation are $x^{-1}Bw^{(1-r)/2-u}z^v$, and both sides of the
third equation are $x^{-1}Bw^{(1-r+2s)/2-u}z^{v-r+2s}$.
Moreover,
\[
P_1\sigma P_1\sigma^{-1}B=w^{-r},\qquad
P_1\sigma P_2\sigma^{-1}B=w^{-s}z^{r-2s}.
\]
Thus \eqref{systemII3-5.1} and \eqref{equationII3-5.1} have a common
solution. By Theorem \ref{mainborsuk_braid}, $\delta$ has the Borsuk--Ulam
property with respect to $\tau_{18}$ if and only if $r$ is even.
\end{proof}

\section{Appendix}

\begin{lemma} \label{lemma-gamma}
Let $\gamma: F(x,y) \rightarrow \mathbb{Z} \oplus \mathbb{Z}$ be the homomorphism defined by $ \gamma(x) = (1,0)$ and $\gamma(y) = (0,1).$ We have;
	
\begin{enumerate}[(1)]
		
		\item The kernel of $\gamma$ is the normal closure subgroup generated by $B = [x,y^{-1}].$
		
		\item If $\gamma(R) = (0,0)$ then $R = \displaystyle \prod_{i=1} (x^{e_{i}} y^{f_{i}} B^{t_{i}} y^{-f_{i}} x^{-e_{i}}),$ 
		for some $e_{i},f_{i},t_{i} $ $\in \mathbb{Z}.$
		
		\item Consider the composition of homomorphisms 
		$P_{2}(T) \stackrel{\eta}{\longrightarrow} F(x,y)  \stackrel{\gamma}{\longrightarrow} \mathbb{Z} \oplus \mathbb{Z},$ where 
		$\eta$ is the projection. We have $\gamma(\eta(P_{i})) = (a_{i}, b_{i})$ for some $a_{i},b_{i} \in \mathbb{Z}.$ 
		Since $\gamma(x^{a_{i}}y^{b_{i}}) = (a_{i}, b_{i}) =  \gamma(\eta(P_{i}))$ then we can write;
		\begin{equation} \left \{\begin{array}{l}
				P_{1} = (x^{a_{1}}y^{b_{1}}A_{1}; m_{1}, n_{1}), \\
				P_{2} = (x^{a_{2}}y^{b_{2}}A_{2}; m_{2}, n_{2}), \\ 
				P_{3} = (x^{a_{3}}y^{b_{3}}A_{3}; m_{3}, n_{3}), \\
			\end{array} \right.
		\end{equation}
		where $A_{1} = \displaystyle \prod_{i=1} (x^{e_{i}} y^{f_{i}} B^{r_{i}} 
		y^{-f_{i}} x^{-e_{i}}),$ $A_{2} = \displaystyle \prod_{i=1} (x^{h_{i}} y^{j_{i}} B^{s_{i}} 
		y^{-j_{i}} x^{-h_{i}})$ and 
		$A_{3} = \displaystyle \prod_{i=1} (x^{k_{i}} y^{l_{i}} B^{t_{i}} 
		y^{-l_{i}} x^{-k_{i}}).$
	\end{enumerate}
\end{lemma}
\begin{proof}
	The items $(2)$ and $(3)$ follows from definition of $\gamma.$ The item $(1)$ follows from \cite[Page 650]{Lyn-50}.
\end{proof}
%%%%%%%%%%%%%%%%%%%%%%%%%%%%%%%%%%%%%%%%%%%%%%%%

The next is an useful result. 

\begin{lemma} \label{lemma-epsilon}
	Let  $ \mathcal{E}: Kernel(\gamma) = <B>   \rightarrow \mathbb{Z}$ be the 
	homomorphism defined by $\mathcal{E}(B) = 1.$ We have;
	
	\begin{enumerate}[(1)]
		
		\item $\mathcal{E}(p(x,y)B^{l}p(x,y)^{-1}) = l.$
		
		\item $\mathcal{E}([x^{n}, y^{k}]) = -nk,$ for all $n,k \in \mathbb{Z}.$
		
		\item If $W_{n,d} = (x^{-n}y)^{d} x^{nd} y^{-d}$  then 
		$\mathcal{E}(W_{n,d}) = \displaystyle \frac{d(d+1)n}{2}$ and $\mathcal{E}(W_{n,-d}) = \displaystyle \frac{d(d-1)n}{2}$ for all $n, d \in \mathbb{Z},$  with $d > 0.$
		
		\item $\mathcal{E}((Bx^{-1})^{n} x^{n}) = n,$ for all $n \in \mathbb{Z}.$

	\end{enumerate}
\end{lemma}
\begin{proof}
	$(1)$ The proof of this item is trivial.
	$(2)$ We have $B = [x, y^{-1}].$ Note that 
	$$
	\begin{array}{l}
		[x,y]  =  y (y^{-1}xyx^{-1})y^{-1} = y [y^{-1}, x] y^{-1} = y B^{-1}y^{-1}, \\
		
		[x^{-1}, y]  =  y x^{-1}(xy^{-1}x^{-1}y)x y^{-1}  = y x^{-1}B x y^{-1}, \\
		
		[x^{-1}, y^{-1}] = x^{-1} ( y^{-1} x y x^{-1}) x = x^{-1} B^{-1} x. \\
		
	\end{array}
	$$
	
	Given $n > 0$ we have;
	\begin{equation} \label{ep-1}
		\begin{array}{l}
			[x^{n}, y] = x(x^{n-1}yx^{-n+1} y^{-1}) x^{-1} (xyx^{-1}y^{-1}) = x[x^{n-1}, y]x^{-1} [x,y],\\
			
			[x^{-n}, y] = x^{-1}(x^{-n+1} y x^{n-1} y^{-1} ) x (x^{-1}yxy^{-1}) = x^{-1}[x^{-(n-1)}, y]x [x^{-1}, y].\\
			
		\end{array}
	\end{equation}

	Therefore, by induction we can prove the following:
	\begin{equation} \label{ep-2}
		\begin{array}{l}
			[x^{n}, y] = \displaystyle \prod_{j=1}^{n} (x^{n-j}[x,y] x^{-n+j})  = \prod_{j=1}^{n} (x^{n-j}y B^{-1} y^{-1} x^{-n+j}), \\
			
			[x^{-n}, y] = \displaystyle \prod_{j=1}^{n} (x^{-n+j}[x^{-1},y] x^{n-j})  = \prod_{j=1}^{n} (x^{-n+j}yx^{-1} B x y^{-1} x^{n-j}). \\
		\end{array}
	\end{equation}
	
	Now, given $k > 0,$ using the same argument as in \eqref{ep-1} and induction we can prove;
	$$
	\begin{array}{l}
		[x^{n}, y^{k}] = \displaystyle \prod_{j=0}^{k-1} y^{j}[x^{n}, y]y^{-j}, \\
		
		[x^{n}, y^{-k}] = \displaystyle \prod_{j=0}^{k-1} y^{-j}[x^{n}, y^{-1}]y^{j}. \\
		
	\end{array}
	$$ 
	
	By \eqref{ep-2} we obtain;
\begin{equation} \label{ep-3}
\begin{array}{l}
[x^{n}, y^{k}] = \displaystyle \prod_{j=0}^{k-1} \left[ \prod_{l=1}^{n} (y^{j}x^{n-l}y B^{-1} y^{-1} x^{-n+l}y^{-j}) \right], \\
			
[x^{n}, y^{-k}] = \displaystyle \prod_{j=0}^{k-1} \left[ \prod_{l=1}^{n} (y^{-j}x^{-n+l}yx^{-1} B x y^{-1} x^{n-l}y^{j}) \right]. \\
		\end{array}
\end{equation} 
	
	Applying the homomorphism $\mathcal{E}$ in the equations \eqref{ep-3} we obtain 
	$$
	\mathcal{E}([x^{n}, y^{k}]) = -nk \,\,\,\,\,\, and \,\,\,\,\,\, \mathcal{E}([x^{n}, y^{-k}]) = nk.
	$$
	
	The prove for the cases $[x^{-n}, y^{k}]$ and $[x^{-n}, y^{-k}]$ are made in the analogous way.
	
	\
	
	(3) Note that $W_{n,1} = x^{-n}y x^{n} y^{-1} = 
	[x^{-n}, y].$ Thus $\mathcal{E}(W_{n,1}) = n$ by item $(2).$ 
	We take $d > 0.$ In this situation we have:
	$$W_{n,d+1} = W_{n,d}(y^{d} x^{-nd}[x^{-n},y] x^{nd} y^{-d}) (y^{d}[x^{-nd},y] y^{-d}).$$
	
	By induction and item $(2)$ we have $\mathcal{E}(W_{n,d+1}) = $ $\mathcal{E}(W_{n,d}) +n +nd = $ 
	$\frac{d(d+1)n}{2} + \frac{2n(d+1)}{2} = $
	$ \frac{(d+1)(d+2)n}{2}.$
	
	Note that 
	$$W_{n,-d} = x^{nd} y^{-d} (W_{n,d})^{-1} y^{d} x^{-nd} [x^{nd}, y^{-d}]. $$
	Thus, $\mathcal{E}(W_{n,-d}) = - \mathcal{E}(W_{n,d})$
	$ +nd^{2} = -$ $\frac{d(d+1)n}{2} +nd^{2} = $ $\frac{d(d-1)n}{2},$ and therefore the result follows.
	
	\
	
	(4) The proof of this item follows from the following relations that are easily proved using induction.
	$$ \begin{array}{l}
		\displaystyle (Bx^{-1})^{n} x^{n} = \prod_{j=0}^{n-1} (x^{-j} B x^{j}),  \,\,\,\,\,\, and  \\
		\displaystyle (Bx^{-1})^{-n} x^{-n} = \prod_{j=1}^{n} (x^{j} B^{-1} x^{-j})
	\end{array}
	$$
	for all $n > 0.$
	
\end{proof}

%%%%%%%%%%%%%%%%%%%%%%%%%%%%%%%%%%%%%%%%%%%%%%%%%%%%%%%%%%%%%%%%%%%%%%%%%%%%%%%%%%%%%%%%%%%%%%%%%%%%%%%%%%%%%%%%%%%%%%%%%%%%%%%%%%%%%%%%%
% BIBLIOGRAPHY
%%%%%%%%%%%%%%%%%%%%%%%%%%%%%%%%%%%%%%%%%%%%%%%%%%%%%%%%%%%%%%%%%%%%%%%%%%%%%%%%%%%%%%%%%%%%%%%%%%%%%%%%%%%%%%%%%%%%%%%%%%%%%%%%%%%%%%%%%

\end{document}